\documentclass[10pt]{amsart}
\usepackage[utf8]{inputenc}
\usepackage[T1]{fontenc}
\usepackage{amsmath}
\usepackage{amssymb}
\usepackage{titlesec}
\usepackage{cite}
\usepackage{enumitem}
\usepackage{hyperref}
\hypersetup{hidelinks}

\newcommand{\R}{\mathbb{R}}
\newcommand{\supp}{\operatorname{supp}}
\titlelabel{\thetitle \quad}
\date{}

\theoremstyle{plain}
\newtheorem{theorem}{Theorem}[section]
\newtheorem{proposition}[theorem]{Proposition}
\newtheorem{lemma}[theorem]{Lemma}
\newtheorem*{princ}{Superfluidity criterion}
\newtheorem{corollary}[theorem]{Corollary}

\theoremstyle{definition}
\newtheorem{remark}[theorem]{Remark}
\newtheorem{example}[theorem]{Example}

\numberwithin{equation}{section}

\title[Critical velocities for the 1D G.--P. equation with traveling measure]{Critical velocities for the 1D Gross--Pitaevskii equation with a traveling measure potential}

\author[D. Arcoya]{David Arcoya}
\address[D. Arcoya ]{Departamento de An\'alisis Matem\'atico, Universidad de Granada, 18071 Granada, Spain}
\email[D. Arcoya]{darcoya@ugr.es}

\author[S. López-Martínez]{Salvador López-Martínez}
\address[S. López-Martínez]{Departamento de Matem\'aticas, Universidad Aut\'onoma de Madrid, Ciudad Universitaria de Cantoblanco, 28049 Madrid, Spain}
\email[S. López-Martínez]{salvador.lopez@uam.es}

\author[M. Martínez-Teruel]{Miguel Martínez-Teruel}
\address[M. Martínez-Teruel]{Departamento de An\'alisis Matem\'atico, Universidad de Granada, 18071 Granada, Spain}
\email[M. Martínez-Teruel]{mmteruel@ugr.es}

\begin{document}

\begin{abstract}
 We study the stationary solutions of the one-dimensional defocusing Gross--Pitaevskii equation with
nonvanishing conditions at infinity in the presence of an impurity that travels at a constant subsonic
velocity. The impurity is described by an arbitrary finite positive Borel measure. We first prove a sharp a
priori lower bound for the modulus of the solutions, which yields the nonexistence of solutions for
subsonic velocities close to the speed of sound. Our main result establishes the existence of two distinct
solutions, a local minimizer of the action and a critical point of mountain pass type, under a natural
hypothesis which, in contrast with the previous results, requires no assumption on the support
of the impurity.
\end{abstract}

\maketitle

\section{Introduction}

One of the hallmarks of superfluidity is the ability of a fluid to flow past an obstacle without dissipation, as long as the relative velocity stays below a critical value \cite{Raman,Onofrio}. A natural setting in which this phenomenon can be studied is a quasi-one-dimensional self-repulsive Bose--Einstein condensate (BEC) through which an impurity travels at constant velocity $v>0$. Describing the profile of the impurity by a finite, positive Borel measure $\mu$ on $\R$ with $\|\mu\|= \mu (\mathbb R)$, the complex wave function $\Psi$ of the condensate is governed by the one-dimensional defocusing Gross--Pitaevskii equation with a moving potential \cite{PitaevskiiStringari,Hakim,AstrakharchikPitaevskii,AntonelliCaliaro1,AntonelliCaliaro2}
\begin{equation}\label{eq:impurity}
    i\partial_t\Psi=-\partial_{xx}\Psi -(1-|\Psi|^2)\Psi + \mu(x-vt)\Psi,\quad (x,t)\in\R^2.
\end{equation}
Since $\mu$ is a measure, $\Psi$ is not expected to be smooth in general. Thus, equation \eqref{eq:impurity} must be understood in the distributional sense. Moreover, as we are interested in a condensate which is at rest with constant density far away from the impurity, equation \eqref{eq:impurity} is supplemented with the nonvanishing condition at infinity
\begin{equation}\label{eq:infinity}
    |\Psi(x,\cdot)|\to 1\quad\text{as } |x|\to\infty.
\end{equation}

In the reference frame of the impurity, i.e. after the change of variables $x\mapsto x-vt$, equation \eqref{eq:impurity} becomes
\begin{equation}\label{eq:obstacle}
    i\partial_t\Psi=iv\partial_x\Psi -\partial_{xx}\Psi -(1-|\Psi|^2)\Psi + \mu(x)\Psi,\quad (x,t)\in\R^2.
\end{equation}
From this point of view, \eqref{eq:obstacle} describes the flow of a condensate past the static obstacle $\mu$, where a flow of constant density is injected at infinity with velocity $v$ \cite{Hakim,Pavloff,Kevrekidis}; see also \cite{FrischPomeauRica} for the higher-dimensional analogue. Both perspectives are equivalent and will be used interchangeably throughout the paper.

Stationary solutions to \eqref{eq:obstacle}, namely time-independent solutions $\Psi(x,t)=\psi(x)$, solve the equation
\begin{equation}
  \label{eq:stationary}
  -\psi''+iv\psi'-(1-|\psi|^2)\psi+\mu(x)\psi=0,\quad x\in\R,
\end{equation}
together with the condition $|\psi(x)|\to1$ as $|x|\to\infty$. Notice that, if $\mu\not=0$, the constants of modulus one are not solutions to \eqref{eq:stationary}.

In the absence of impurity, i.e. for $\mu= 0$, equation \eqref{eq:impurity} is the classical defocusing Gross--Pitaevskii equation. In this homogeneous case, traveling-wave solutions to \eqref{eq:impurity} moving with velocity $v$ are solutions to equation \eqref{eq:stationary}. The finite-energy solutions to \eqref{eq:stationary} with $\mu= 0$ are completely classified, see \cite{BGS} and the references therein. Namely, besides the constants of modulus one, for every subsonic {velocity} $v\in[0,\sqrt2)$ there exists a unique (up to translations and phase shifts) nontrivial solution to \eqref{eq:stationary}, the so-called \emph{dark soliton}, which is explicit:
\begin{equation}\label{eq:darksoliton}
    \psi_v^\infty(x)=\sqrt{\frac{2-v^2}{2}}\,\tanh\left(\frac{\sqrt{2-v^2}}{2}\,x\right)+i\frac{v}{\sqrt2},\quad x\in\R,
\end{equation}%
whereas no nontrivial stationary solutions exist for $v\geq\sqrt2$.
For $v=0$,  $\psi_0^\infty$ is the so-called black soliton.
Dark solitons will play an essential role in the description of the dynamics of \eqref{eq:obstacle} for $\mu\neq 0$, as we explain below.

In the general case $\mu\not= 0$, the following formal principle is suggested by physical experiments \cite{Raman,Onofrio,Engels,Dries} and by numerical simulations \cite{FrischPomeauRica,Hakim,Pavloff,PhamBrachet,Tuckerman,Kevrekidis}:

\medskip
\begin{princ}
Given $\mu\not=0$, there exists a critical velocity $v_c(\mu)\in (0,\sqrt 2)$ such that
\begin{enumerate}[label=(\alph*)]
    \item if $0<v<v_c(\mu)$, then \eqref{eq:stationary} admits at least two solutions, one of them being stable and the other one unstable;
    \item if $v_c(\mu)<v<\sqrt2$, then \eqref{eq:stationary} admits no solutions.
\end{enumerate}
\end{princ}
\medskip

The physical picture behind this dichotomy is the following. For $v<v_c(\mu)$, initial configurations close to the stable state remain close to it for all times, and the obstacle experiences no drag. Still for $v<v_c(\mu)$, initial configurations close to the unstable state relax to the stable one after a transient in which the excess of energy is emitted in the form of dispersive sound waves and a few dark solitons, and afterwards remain close to the stable state without losing further energy. At $v=v_c(\mu)$, the two states merge and disappear for larger velocities. Finally, for $v_c(\mu)<v<\sqrt2$, dark solitons are repeatedly emitted downstream and no stationary regime is reached.

In other words, $v_c(\mu)$ is a threshold for superfluidity in the sense that, below it, traveling without dissipation of energy is allowed, while above it, a sort of drag force manifests itself through the continuous emission of dark solitons. For this reason, we shall refer to the previous statement as the \emph{superfluidity criterion}, by analogy with the classical Landau criterion \cite{PitaevskiiStringari}. We stress that, as opposed to the Landau criterion, the critical velocity $v_c(\mu)$ is strictly smaller than the speed of sound $\sqrt2$, {the dissipation mechanism being the nucleation of solitons rather than the emission of phonons \cite{Hakim,Pavloff,AstrakharchikPitaevskii}. The one-dimensional picture mirrors the higher-dimensional one, where the role of dark solitons is played by vortices \cite{FrischPomeauRica,Tuckerman}.}

The superfluidity criterion was first established by Hakim \cite{Hakim} for a point obstacle $\mu=M\delta_0$, $M>0$. The existence of the two stationary solutions follows from an explicit construction: two dark solitons of the form \eqref{eq:darksoliton} are suitably translated and glued at the origin so that the jump condition on the derivative imposed by the Dirac mass is fulfilled. This matching is possible if and only if $v$ lies below an explicit critical velocity $v_c(M)$, which yields at the same time the nonexistence part of the criterion. In addition, numerical computations in \cite[Section~3]{Hakim} suggest the stability of one of the solutions and the instability of the other one (see \cite{AntonelliCaliaro1,IanniLeCozRoyer} for related rigorous results on the Dirac delta potential). In the same work, Hakim also analyzed, by means of formal asymptotic expansions and numerical experiments, the case of weak potentials, i.e. of small amplitude, and of slowly varying potentials, obtaining a similar scenario, which has been recently confirmed in part, in the perturbative regime, by Antonelli and Caliaro \cite{AntonelliCaliaro2} (see also Pelinovsky and Kevrekidis~\cite{PelinovskyKevrekidis} for the case $v=0$). However, beyond the Dirac delta case, the critical velocity has not been rigorously determined.

For general obstacles, the existence part of the superfluidity criterion was rigorously addressed by Mari\c{s} \cite{Maris}, who considered a positive Borel measure $\mu$ of bounded total variation. His approach is based on the hydrodynamic form of the equation \eqref{eq:stationary}. Indeed,  writing every    finite energy function $\psi$  with $|\psi|>0$ on $\R$ as $\psi=(1+u)e^{i\theta}$ for some real phase $\theta$  \cite{BGS,DeLaireLopezMartinez},     we deduce that   the shifted amplitude $u:=|\psi|-1$ (simply called \emph{amplitude} in the sequel) belongs to the open set
\[
X:=\Big\{u\in H^1(\R):\ \inf_{\R}u>-1\Big\}.
\]
 In particular, if $\psi$ is a finite energy solution to \eqref{eq:stationary} with $|\psi|>0$, then $u:=|\psi|-1\in X$ solves
\begin{equation}
  \label{eq:mainequation}
  -2u''+W_{v}'(u)+2(1+u)\mu(x)=0,\quad x\in\R,
\end{equation}
where
\begin{equation}\label{eq:W}
W_{v}(s)=\frac14\,s^2(s+2)^2\left(2-\frac{v^2}{(1+s)^2}\right),\qquad s>-1.
\end{equation}
Conversely, as observed by Mari\c{s}, every solution $u\in X$ to \eqref{eq:mainequation} gives rise, through a suitable phase $\theta$, to a finite energy solution $\psi=(1+u)e^{i\theta}$ to \eqref{eq:stationary}. Moreover, for $v>0$, every finite energy solution $\psi$ to \eqref{eq:stationary} satisfies $|\psi|>0$ on $\R$ (see Section~\ref{subsec:actionJ}), so that no solution is lost by this restriction.
Therefore, \eqref{eq:stationary} and \eqref{eq:mainequation} are equivalent up to a constant phase, and, in the spirit of Mari\c{s}, we shall adopt the formulation \eqref{eq:mainequation} throughout the paper. Equation \eqref{eq:mainequation} is always understood in the distributional sense.

The main result of Mari\c{s} \cite[Theorem 1.1]{Maris} (see also \cite[Remarks 4.2 and 5.3]{Maris}) states that there exist two explicit functions $\varphi_1>\varphi_2>0$ on $[0,\sqrt2)$ such that, for every $v\in(0,\sqrt2)$:
\begin{enumerate}[label=(\alph*)]
    \item if $\|\mu\|<\varphi_1(v)$, then \eqref{eq:mainequation} admits a solution;\label{item:Maris_thm_localmin}
    \item if $\|\mu\|<\varphi_2(v)$ and $\mu$ has compact support, then \eqref{eq:mainequation} admits a second solution.\label{item:Maris_thm_MP}
\end{enumerate}

Equivalently, since $\varphi_1$ and $\varphi_2$ are decreasing (see Section~\ref{sec:localmin} and \cite[Fig.~1]{Maris}), for a fixed obstacle $\mu$ with $\|\mu\|<\varphi_1(0)$, a first solution exists provided $v<\varphi_1^{-1}(\|\mu\|)$, and, if moreover $\|\mu\|<\varphi_2(0)$ and $\mu$ is compactly supported, a second solution exists provided $v<\varphi_2^{-1}(\|\mu\|)$. On the other hand, {if $\|\mu\|\geq\varphi_1(0)$ (resp.\ $\|\mu\|\geq\varphi_2(0)$), then part~\ref{item:Maris_thm_localmin} (resp.\ part~\ref{item:Maris_thm_MP}) gives no information for any velocity.}

The existence proofs of Mari\c{s} rely on the variational structure of equation \eqref{eq:mainequation}. The first solution is a local minimizer of a suitable action functional, which suggests, although it does not prove, its stability, as predicted by the superfluidity criterion. The second solution is obtained as a min-max critical point of mountain pass type of the same functional, and it is the natural candidate for the unstable solution predicted by the criterion. This is also the strategy that we adopt in this paper; we give more details below.

{
We remark that the superfluidity criterion predicts that the second solution should exist regardless of the support of the impurity. In this respect, the compact support assumption in \ref{item:Maris_thm_MP} is most likely technical, and the existence of a second solution at subsonic velocities for general, not necessarily compactly supported, impurities was left open in \cite{Maris}.

Let us also mention that, for $v\ge\sqrt2$, there are no solutions for the Dirac delta \cite{Maris}, and it was formally argued in \cite{Hakim,Maris} that the same should happen for general impurities. However, for a repulsive square well, Pavloff \cite{Pavloff} found localized stationary solutions at specific supersonic velocities. In any case, the superfluidity criterion predicts that the critical velocity for nonexistence is subsonic. Thus, for a general impurity, the nonexistence of solutions at subsonic velocities above the critical one {also} remains open.
}

{It is worth pointing out that the two extra hypotheses imposed in \ref{item:Maris_thm_MP} are not required to prove the mountain pass geometry, which holds as soon as the hypothesis of \ref{item:Maris_thm_localmin} is fulfilled} \cite[Remark 5.3]{Maris}{. Moreover, even if the strong (in $H^1(\R)$) Palais--Smale condition is not known to hold in general, only weak convergence is enough to find a mountain pass solution. Nevertheless, strong compactness being unavailable, the standard arguments do not guarantee that this second solution is different from the local minimizer.  The extra hypotheses are imposed by Mari\c{s} in order to separate the mountain pass solution from the local minimizer via the version of the mountain pass theorem due to Ghoussoub and Preiss \cite{GhoussoubPreiss}, which provides Palais--Smale sequences with an additional localization property.}

In this paper we address the two questions left open in \cite{Maris} for an arbitrary finite positive Borel measure $\mu$, that is, with no compact support assumption on the impurity: the nonexistence of solutions at subsonic velocities above a critical threshold, and the existence of a second solution distinct from the local minimizer.

Our first result is an a priori estimate for the solutions to \eqref{eq:mainequation}.
Let us consider the dark soliton amplitude $u_v^\infty:=|\psi_v^\infty|-1$. Since the correspondence between dark solitons, up to a constant phase, and their amplitudes is one-to-one, in the sequel we shall simply call $u_v^\infty$ the dark soliton, unless there is risk of confusion. The dark soliton sets a minimal depth, i.e. we show that the solutions to \eqref{eq:mainequation} are bounded below by
\begin{equation}\label{eq:dv}
d_v:=\min_{\R} u_v^\infty
={-1+\frac{v}{\sqrt2}}\in(-1,0),\qquad v\in(0,\sqrt2),
\end{equation}
 whatever the impurity is.

\begin{theorem}\label{thm:lowerbound}
Let $\mu$ be a finite positive Borel measure and $v\in(0,\sqrt2)$. Every solution $u\in X$ to \eqref{eq:mainequation} satisfies, for every $x\in\R$,
\begin{align}
    d_v&\le u(x)\le0,\label{eq:bound-u}
    \\
    u'(x^+)^2&\le W_{v}(u(x)).\label{eq:bound-uprime}
\end{align}
\end{theorem}

Here $u'(x^+)$ denotes the right limit of $u'$ at $x$. Indeed, since $\mu$ may have atoms, the derivative of a solution is in general only a function of locally bounded variation, with jump discontinuities at the atoms of $\mu$ {(see Remark~\ref{rem:regdecay} in Section~\ref{sec:properties})}. The upper bound $u\le0$ in \eqref{eq:bound-u} and, on the unbounded intervals where $\mu$ vanishes, the lower bound $u\ge d_v$ were already obtained in \cite{Maris}; the point of Theorem~\ref{thm:lowerbound} is that the lower bound holds everywhere, in particular on the support of $\mu$. Observe also that, for $\mu\equiv0$ and $u=u_v^\infty$, the lower bound in \eqref{eq:bound-u} is attained at {$x=0$} and \eqref{eq:bound-uprime} holds with equality, so that both estimates are optimal.

Besides its intrinsic interest, Theorem \ref{thm:lowerbound} yields a necessary condition for the existence of solutions, and hence the nonexistence part of the superfluidity criterion in the subsonic range. To the best of our knowledge, this is the first nonexistence result for subsonic velocities and general impurities.
\begin{corollary}\label{thm:nonexist}
Let $\mu$ be a finite positive Borel measure and $v\in(0,\sqrt2)$. If \eqref{eq:mainequation} admits a solution $u\in X$, then
\begin{equation}\label{eq:necessary}
\sup_{x\in\R}\int_{\R}e^{-\sqrt{2-v^2}\,|x-y|}\,d\mu(y)\ \le\ \frac{2(2-v^2)^{\frac32}}{v(\sqrt2+v)}.
\end{equation}
Consequently, for every $\mu\not= 0$,  there exists $\bar v\in (0,\sqrt2)$, such that \eqref{eq:mainequation} has no solution in $X$ for $v\in (\bar v,\sqrt2)$.
\end{corollary}

Corollary~\ref{thm:nonexist} concerns subsonic velocities. In the supersonic range, the nonexistence expected in \cite{Maris} for every compactly supported impurity does not hold in general: in Example~\ref{ex:supersonic} we exhibit, for every $v>\sqrt2$, a bounded and compactly supported impurity for which \eqref{eq:mainequation} has a solution in $X$. This is in line with the observations in \cite{Pavloff}.

We now turn to the existence results observing that the solutions to \eqref{eq:mainequation} in $X$ are the critical points of the action functional
\begin{equation}
			\label{eq:energy}
J_v(u)=\int_\R\Big(|u'|^2+W_{v}(u)\Big)dx+\int_\R u(u+2)\,d\mu,\qquad u\in X.
\end{equation}
 Let us recall the function introduced by Mari\c{s} \cite{Maris}:
\begin{equation}\label{defhv}
h_v(a)=\inf\Big\{J_v(u):\ u\in X,\ \inf_{\R}u=a\Big\},\qquad a\in[d_v,0],
\end{equation}
that is, the least action among the configurations whose minimal amplitude is $a$. The function $h_v$ is continuous, $h_v(0)=0$, and (see \cite[Lemma 2.3]{Maris})
 $h_v(d_v)=S_v-\big(1-\frac{v^2}{2}\big)\| \mu\|$, where $S_v$ is the action in the homogeneous case ($\mu=0$) of the dark soliton $u_v^\infty $; i.e.,
 \begin{equation} \label{eq:Sv}
S_v:=\int_\R\Big(|(u_v^\infty)'|^2+W_v(u_v^\infty)\Big)dx=\frac{4+v^2}{3}\sqrt{2-v^2}-2v\arccos\Big(\frac{v}{\sqrt2}\Big)>0 .
\end{equation}
Therefore,
\[
h_v(d_v)\ge0\quad\Longleftrightarrow\quad \|\mu\|\le\varphi_1(v)=\frac{2S_v}{2-v^2},
\]
which is precisely the smallness condition in part~\ref{item:Maris_thm_localmin} of Mari\c{s}' result \cite[Remark 4.2]{Maris}. {Our first hypothesis, already considered by Mari\c{s}, states that the velocity $v$ satisfies the condition}
\begin{equation}
    \text{there exists }a\in \big[d_v,0\big)\ \text{such that}\ h_v(a)\geq 0.\tag{$A_1$}\label{hyp:H1}
\end{equation}
Hypothesis \eqref{hyp:H1} is the condition under which \cite[Theorem~4.1]{Maris} establishes the existence of a local minimizer of $J_v$; the smallness condition $\|\mu\|<\varphi_1(v)$ in part~\ref{item:Maris_thm_localmin} of Mari\c{s}' result is merely a sufficient condition for it.

For a given measure $\mu$, we  consider the set $V_1(\mu)=\{v\in (0,\sqrt{2}):\ \text{\eqref{hyp:H1} holds}\}$. In agreement with the superfluidity criterion,
Theorem~\ref{thm:H1} below shows that $V_1(\mu)$ is an interval starting at zero.

\begin{theorem}\label{thm:H1}
Let $\mu$ be a finite positive Borel measure such that $V_1(\mu)\neq\emptyset$. Then $V_1(\mu)$ is an interval with left endpoint $0$ and right endpoint $v_1(\mu)\in(0,\sqrt2)$. Moreover, for every $v\in V_1(\mu)$, equation \eqref{eq:mainequation} admits a solution which is a local minimizer of $J_v$.
\end{theorem}
The proof uses that, for every $u\in X$ and every fixed $a$, $J_v(u)$ and $h_v(a)$ are nonincreasing with respect to $v$, which implies that \eqref{hyp:H1} is inherited by smaller velocities.
With the notation of Theorem \ref{thm:H1} and Corollary \ref{thm:nonexist}, one clearly has $v_1(\mu)\le v_c(\mu)\le\bar v$, where $v_c(\mu)$ is understood as the supremum of the velocities $v\in(0,\sqrt2)$ for which \eqref{eq:mainequation} has a solution. In  Section~\ref{sec:examples} we show  that both preceding inequalities can be strict.

Our main new hypothesis imposes that the velocity $v$ satisfies
\begin{equation}
    h_v(d_v)>\min_{a\in [d_v,0]}h_v(a),\tag{$A_2$}\label{hyp:H2}
\end{equation}
that is,  that the global minimum of $h_v$ is attained
at an interior depth (recall that $h_v(0)=0$ and that $h_v<0$ near $0$).

Setting $V_2(\mu)=\{v\in (0,\sqrt{2}) \, :\, \text{\eqref{hyp:H2} holds}\}$,
our main existence result, which only assumes \eqref{hyp:H2} via the set
$V_2(\mu)$, reads as follows.

\begin{theorem}\label{thm:H2}
Let $\mu$ be a finite positive Borel measure such that $V_2(\mu)\neq\emptyset$. Then, for every $v\in V_2(\mu)$, equation \eqref{eq:mainequation} admits two distinct solutions $u_1,u_2\in X$, where $u_1$ is a local minimizer of $J_v$ and $u_2$ is a critical point of $J_v$ of mountain pass type. Moreover, $d_v<\inf_\R u_1<0$ and
\[
J_v(u_1)=\min_{[d_v,0]}h_v<0,\qquad J_v(u_1)<J_v(u_2)<J_v(u_1)+S_v .
\]
If, in addition, $\|\mu\|<\varphi_1(v)$, then $J_v(u_2)>0$.
\end{theorem}

In particular, $u_2$ has higher action than $u_1$, so that $u_2$ represents an
excited state, whose action stays below that of $u_1$ with a free dark soliton
added. Moreover, $u_1$ is a solution of least action: by Theorem~\ref{thm:lowerbound}, every solution $w\in X$ to \eqref{eq:mainequation} satisfies $\inf_{\R}w\in[d_v,0]$, and hence $J_v(w)\ge h_v(\inf_{\R}w)\ge\min_{[d_v,0]}h_v=J_v(u_1)$.

Hypothesis \eqref{hyp:H2} has a simple geometric meaning, which is also the
guiding thread of the proof. Every continuous path in $X$ joining
$\{\inf_{\R}u>d_v\}$ to $\{\inf_{\R}u<d_v\}$ must cross the set
$\Sigma_v:=\{u\in X:\ \inf_{\R}u=d_v\}$, on which $J_v\ge h_v(d_v)$, whereas
$J_v$ is unbounded from below on $\{\inf_{\R}u<d_v\}$. By \eqref{hyp:H2},
$\Sigma_v$ is a barrier between a well of $J_v$, whose bottom is the local
minimizer $u_1$, and configurations of arbitrarily negative action. This
yields the mountain pass geometry, with a mountain pass level
$c(v)\ge h_v(d_v)>J_v(u_1)$.

The main difficulty is the lack of compactness, together with the fact that
$J_v$ is only defined on the open set $X$ and tends to $-\infty$ along bounded
sequences approaching $\partial X$ (see Remark~\ref{rem:Jv-boundary}). To deal with the latter, we use a
mountain pass theorem in open sets due to Arcoya and Sportelli
\cite{ArcoyaSportelli}, stated in the framework of Szulkin's critical point
theory \cite{Szulkin} for functionals that blow up at the boundary; we
observe that, for $C^1$ functionals, its proof still works under a weaker
condition, which is satisfied by $J_v$ (see Theorem~\ref{thm:AS}). This weaker condition follows from a lemma of de Laire and L\'opez-Mart\'inez \cite[Lemma~3.7]{DeLaireLopezMartinez}, which was used in that work for a similar purpose, in combination with a deformation lemma and the monotonicity trick. As for
compactness, we show that Palais--Smale sequences can only lose compactness
through the escape of dark solitons to infinity, each of them carrying the
action $S_v$. Hence, a noncompact Palais--Smale sequence at the level $c(v)$
would produce a solution $w$ to \eqref{eq:mainequation} with
$J_v(w)\le c(v)-S_v$. This is ruled out by two estimates: on the one hand, we
construct a path showing that $c(v)<J_v(u_1)+S_v$; on the other hand,
$J_v(w)\ge J_v(u_1)$, since $u_1$ is a solution of least action. It is in
this last estimate that the choice of the level $d_v$ for the barrier
becomes essential, through Theorem~\ref{thm:lowerbound}.

Contrary to Theorem \ref{thm:H1}, we are not able to prove in general that $V_2(\mu)$ is an interval. However, by Corollary~\ref{cor:interval}, $\big(0,\varphi_1^{-1}(\|\mu\|)\big]\subset V_1(\mu)\cap V_2(\mu)$ whenever $\|\mu\|<\varphi_1(0)$.

{Since the hypothesis of part \ref{item:Maris_thm_localmin} of Mari\c{s}' result implies \eqref{hyp:H2}, Theorem \ref{thm:H2} contains both parts of Mari\c{s}' result: under the sole smallness condition $\|\mu\|<\varphi_1(v)$, it provides two distinct solutions for an arbitrary finite measure $\mu$, thus removing the compact support assumption of part \ref{item:Maris_thm_MP} and improving the threshold $\varphi_2$ to $\varphi_1$. It does not contain, however, the more general existence result of \cite[Theorem 4.1]{Maris} under \eqref{hyp:H1} alone, since neither of the two hypotheses implies the other: for every $v\in(0,\sqrt2)$ we exhibit measures $\mu$ with $v\in V_2(\mu)\setminus V_1(\mu)$, and measures $\mu$ with $v\in V_1(\mu)\setminus V_2(\mu)$. } For the Dirac delta $\mu=M\delta_0$, we also show in Section~\ref{sec:examples} that the thresholds $\Lambda_1(v)<\Lambda_2(v)$ on the mass given there for \eqref{hyp:H1} and \eqref{hyp:H2} are sharp, so that $V_1(M\delta_0)\subset V_2(M\delta_0)$.

Our results are of a stationary nature: the stability of $u_1$ and the instability of $u_2$ predicted by the superfluidity criterion, as well as whether $V_2(\mu)$ is always an interval, remain open.

The rest of the paper is organized as follows. In Section~\ref{sec:preliminaries} we introduce the action $J_v$
and collect the properties of
 the mirrored soliton tails $u_a$ obtained from the dark soliton. Section~\ref{sec:properties} is devoted to the regularity of the solutions and to the proofs of Theorem~\ref{thm:lowerbound} and Corollary~\ref{thm:nonexist}; it also contains Example~\ref{ex:supersonic}. In Section~\ref{sec:marco} we study the  properties of the action $J_v$ and the function $h_v$. Section~\ref{sec:localmin} deals with the local minimizer and the proof of Theorem~\ref{thm:H1}, and Section~\ref{sec:mountainpass} with the mountain pass solution and the proof of Theorem~\ref{thm:H2}. In Section~\ref{sec:examples} we compare hypotheses \eqref{hyp:H1} and \eqref{hyp:H2} and present the examples.

\section{Preliminaries}
\label{sec:preliminaries}

Throughout the paper, $\mu$ is a nontrivial, positive and finite Borel measure on
$\mathbb{R}$, except when we explicitly consider the homogeneous case $\mu=0$, and we write $\|\mu\|:=\mu(\mathbb{R})$. We endow $H^1(\mathbb{R})$ with the norm
$\|u\|_{H^1(\mathbb{R})}^2=\|u'\|_{L^2(\mathbb{R})}^2+\|u\|_{L^2(\mathbb{R})}^2$,
and we shall repeatedly use the embedding
$H^1(\mathbb{R})\hookrightarrow L^\infty(\mathbb{R})$ with its optimal constant, that is,
$\|u\|_{L^\infty(\mathbb{R})}\le\frac1{\sqrt2}\|u\|_{H^1(\mathbb{R})}$ for every $u\in H^1(\mathbb{R})$. Unless otherwise stated, the velocity $v$ belongs to $(0,\sqrt2)$; the only exception is Example~\ref{ex:supersonic}, where $v>\sqrt2$.

\subsection{The potential \texorpdfstring{$W_{v}$}{Wv} and the function \texorpdfstring{$F_{v}$}{Fv}.}\label{subsec:action}
We   consider the functions $W_v$ given by \eqref{eq:W}
and $F_v$ defined by
\begin{equation}\label{eq:defF}
F_{v}(a):=\int_a^0\sqrt{W_{v}(s)}\,ds,\qquad a\in[{d_v},0].
\end{equation}
Observe that $F_v$ is well defined since $W_{v}\ge0$ on $[{d_v},0]$. The properties of $W_{v}$ and $F_{v}$ are summarized in the following lemma. The proof is elementary and we omit it.

\begin{lemma}\label{lem:Wprops}
The potential $W_{v}$ and the function $F_{v}$ satisfy:
\begin{enumerate}[label=(\alph*)]
\item $W_{v}$ vanishes on $(-1,\infty)$ exactly at $a={d_v}$ and
$a=0$, is negative precisely on $(-1,{d_v})$ and positive on $({d_v},0)\cup(0,\infty)$.
\item  $W_{v}'>0$ on $(-1,\beta)\cup(0,\infty)$ and $W_{v}'<0$ on $(\beta,0)$, where
\begin{equation*}\label{eq:beta}
\beta=-1+\sqrt{\frac{v^{2}+\sqrt{v^{4}+16v^{2}}}{8}}\in(d_v,0).
\end{equation*}
\item There exists a constant $C_v>0$ such that $0\le W_{v}'(a)-2(2-v^{2})a\le C_v a^{2}$ for every $a\in[{d_v},0]$.
\item
$F_{v}(0)=0$, $F_{v}(a)>0$  and  $F_v$ is decreasing, with  $F_{v}'(a)=-\sqrt{W_{v}(a)}$ for $a\in [{d_v},0)$.
\item For every $a\in[{d_v},0]$
we have
\begin{equation*}\label{eq:Wbounds}
\sqrt{W_{v}(a)}\le\frac{\sqrt{2-v^{2}}}{2}\,|a|(a+2)
\quad \text{and} \quad
F_{v}(a)
\le\frac{\sqrt{2-v^{2}}}{2}a^2 .
\end{equation*}
\end{enumerate}
\end{lemma}

 The estimate in the following lemma was already observed in
\cite[Remark~2.1]{Maris}. It relates the part of the action that does not
involve $\mu$ to the function $F_v$, which highlights the key role played by
the latter.

\begin{lemma}\label{lem:maris22}
Let $x,y\in\mathbb{R}$ with $x<y$, and let $u\in H^1(x,y)$ take values in
$[{d_v},0]$. Then
\[
\int_x^y\big(|u'|^2+W_{v}(u)\big)\,dt\ \ge\ 2\,\big|F_{v}(u(y))-F_{v}(u(x))\big| ,
\]
with equality if $u$ is monotone on $(x,y)$ and $|u'|=\sqrt{W_{v}(u)}$ a.e.
Moreover, the inequality and the equality case remain true if $x=-\infty$ or $y=+\infty$,
with $u(x)$ or $u(y)$ replaced by $0$, respectively.
\end{lemma}
\begin{proof}
Since $W_{v}\ge0$ on $[{d_v},0]$, we have $|u'|^2+W_{v}(u)\ge2|u'|\sqrt{W_{v}(u)}
$ a.e. in $(x,y)$.
By
the chain rule and $F_{v}'=-\sqrt{W_{v}}$, we obtain
$|u'|^2+W_{v}(u)\ge 2|(F_{v}\circ u)'|$ a.e. in $(x,y)$.
Integrating,
$\int_x^y(|u'|^2+W_{v}(u))\ge2\int_x^y|(F_{v}\circ u)'|\ge2|F_{v}(u(y))-F_{v}(u(x))|$. Equality requires
$|u'|=\sqrt{W_{v}(u)}$ a.e. and $(F_{v}\circ u)'$ of constant sign, which is the case under the
stated hypotheses. If $y=+\infty$, then $u(t)\to0$ as $t\to+\infty$, because $u\in H^1(x,\infty)$, so that $F_v(u(t))\to F_v(0)=0$; applying the previous case on $(x,R)$ and letting $R\to+\infty$ gives the result. The case $x=-\infty$ is analogous.
\end{proof}

\subsection{The action \texorpdfstring{$J_v$}{Jv}.}\label{subsec:actionJ}

Equation \eqref{eq:obstacle} can be formally regarded
as a Hamiltonian system \cite{Hakim,PhamBrachet,AntonelliCaliaro1} with
Hamiltonian $H_{v}=E-vP$, where $E$ is the energy functional and  $P$ is the
renormalized momentum defined for nonvanishing $\Psi$ of finite energy by
\[
E(\Psi)=\int_{\R}\left(\frac12|\partial_x \Psi|^2+\frac14(1-|\Psi|^2)^2\right)dx - \frac12\int_\R(1-|\Psi|^2)\,d\mu,
\]
and
\[
P(\Psi)=\frac12\int_\R\langle i\partial_x\Psi,\Psi\rangle\Big(\frac{1}{|\Psi|^2}-1\Big)\,dx,\qquad \langle z,w\rangle=\operatorname{Re}(z\overline{w}).
\]
Formally, $P$ is a renormalization of $-\frac12\int_\R\langle i\partial_x\Psi,\Psi\rangle\,dx$, which is not finite in general under \eqref{eq:infinity}; see \cite{BGS}.

 For a nonvanishing time-independent function $\Psi (x,t)=\psi(x)=(1+u(x))e^{i\theta (x)}$ in the energy space we
 have
\[
E(\psi)=\int_{\R}\left(\frac12| u'|^2
+ \frac12 (1+u)^2 (\theta ')^2+\frac14 (1-(1+u)^2)^2\right)dx - \frac12\int_\R (1-(1+u)^2) \,d\mu,
\]
and
\[
P(\psi)=\frac12\int_\R\langle i\psi',\psi\rangle\,\frac{1-|\psi|^2}{|\psi|^2}\,dx=-\frac12\int_\R(1-(1+u)^2)\,\theta'\,dx.
\]
 We recall that, for $v>0$, every finite energy solution $\psi$ to \eqref{eq:stationary} satisfies $|\psi|>0$ on $\R$. Indeed, the imaginary part of \eqref{eq:stationary} yields $\operatorname{Im}(\overline{\psi}\psi')=\frac v2(|\psi|^2-1)$ on $\R$, which cannot hold at a zero of $\psi$. Hence such a solution can be written as $\psi=(1+u)e^{i\theta}$ with $u\in X$. Moreover,   the imaginary part of the equation \eqref{eq:stationary} gives $((1+u)^2\theta')'=\frac v2((1+u)^2)'$, which, taking into account that $u\to 0$ and $\theta'\to0$ at infinity, yields
\begin{equation}\label{eq:massconservation}
\theta'=\frac v2\Big(1-\frac1{(1+u)^2}\Big).
\end{equation}

Conversely, given $u\in X$, let $\theta_u$ be defined (up to an additive constant) by \eqref{eq:massconservation}. Recalling the definition of $W_v$ given in \eqref{eq:W}, we deduce that
\[
\frac14(1-(1+u)^2)^2 +\frac12(1+u)^2 (\theta_u')^2 +\frac v2(1-(1+u)^2) \theta_u' =\frac12W_{v}(u).
\]
Substituting this in $H_{v}$,    using   that  $-\frac12(1-(1+u)^2)=\frac12u(u+2)$ and also recalling that  $J_v$ is defined by \eqref{eq:energy} in  the open set $X$, we get
\[
H_v(\psi) =H_v\big((1+u)e^{i\theta_u}\big) = \frac{1}{2} J_v(u)
.
\]
In other words, $J_v$ is, up to the factor $2$, the restriction of the action $H_{v}$ to the set of configurations whose phase is dictated by  \eqref{eq:massconservation}. In particular, the critical points of the $C^1$-functional $J_v$ on $X$ (i.e., the  solutions to \eqref{eq:mainequation}) correspond exactly to the solutions to \eqref{eq:stationary} with nonvanishing modulus (see also \cite{Maris}), i.e. to the critical points of $H_{v}$ in the nonvanishing energy space.
We shall refer to $J_v$ as the \emph{action}. Note that  $J_v$ (and $H_v$) depend also on the impurity $\mu$; since $\mu$ is fixed, we omit this dependence from the notation.
The functional-analytic properties of $J_v$
are collected in Section~\ref{sec:marco}.

\subsection{The free action and the mirrored soliton tails \texorpdfstring{$u_a$}{ua}.}\label{subsec:unperturbed}

When $\mu=0$ we obtain the unperturbed functional, also called \emph{free action} in the sequel,
\begin{equation}\label{funcional no perturbado}
J_v^\infty(u)=\int_{\mathbb{R}}(u')^2dx+\int_{\mathbb{R}}W_{v}(u)\,dx ,
\end{equation}
which is invariant under translations. The dark soliton $u_v^\infty=|\psi_v^\infty |-1$
attains its minimum $d_v$ at the origin and satisfies $J_v^\infty(u_v^\infty)=S_v$ (see \eqref{eq:dv} and \eqref{eq:Sv}).

The following lemma shows that, up to translations, $u\equiv0$ and $u_v^\infty$
are the only critical points of $J_v^\infty$ in $X$. This is the counterpart,
in the variable $u$, of the well-known classification of the finite energy
traveling waves of the Gross--Pitaevskii equation; see
\cite[Theorem~1]{BGS} and also \cite[Section~3]{Maris} for the proof.

\begin{lemma}\label{lem:classification}
If $u\in X$ is a critical point of $J_v^\infty$, then either
$u\equiv0$, or there exists $x_{0}\in\mathbb{R}$ such that
$u=u_v^{\infty}(\cdot-x_{0})$. \qed
\end{lemma}

 For $a\in[d_v,0]$, removing from the dark soliton $u_v^\infty$ the part below
the level $a$ and gluing the two remaining tails produces a one-parameter
family of functions which will be used repeatedly, and which we call \emph{mirrored soliton tails}. These are the functions
obtained by Hakim \cite{Hakim} as the stationary solutions for
$\mu=M\delta_0$, and later exploited by Mari\c{s} \cite[Lemma~2.2]{Maris} as comparison
functions for general measures. More precisely, for $a\in[d_v,0)$ we define
\[
u_a(x):=u_v^\infty\big(|x|+x_a\big),\qquad x\in\mathbb{R},
\]
where $x_a\ge0$ is the unique point such that $u_v^\infty(x_a)=a$, and we set $u_0:\equiv0$. Since $u_v^\infty$ is even, nondecreasing on $[0,\infty)$ and satisfies $(u_v^\infty)'=\sqrt{W_v(u_v^\infty)}$ on $[0,\infty)$, the function $u_a$ solves
\begin{equation}
\label{eq:defua}
u'=-\sqrt{W_{v}(u)}\ \text{ on }(-\infty,0],
\qquad
u'=\sqrt{W_{v}(u)}\ \text{ on }[0,\infty),
\qquad u(0)=a .
\end{equation} In particular, $x_{d_v}=0$, so that $u_{d_v}=u_v^\infty$, while for $a\in(d_v,0)$ the bottom $(-x_a,x_a)$ of the dark soliton has been removed.
Then $u_a\in X$ is even, takes values in $[a,0]$, is nonincreasing on $(-\infty,0]$ and
nondecreasing on $[0,\infty)$, tends to $0$ at $\pm\infty$, satisfies
$|u_a'|=\sqrt{W_{v}(u_a)}$, and depends continuously on $a$ in $H^1(\mathbb{R})$. Moreover, in view of the definition of $F_{v}$ given in
 \eqref{eq:defF},
\[
\int_{-\infty}^{0}\!\big(|u_a'|^2+W_{v}(u_a)\big)dx
=\int_{0}^{\infty}\!\big(|u_a'|^2+W_{v}(u_a)\big)dx=2F_{v}(a),
\]
which implies
\begin{equation}\label{eq:Eua}
J_v^\infty(u_a)=4F_{v}(a), \qquad \text{for every } a\in [d_v,0].
\end{equation}
In particular, since $u_{d_v}=u_v^\infty$ and $F_v$ is decreasing, we have
$4F_v(a)\le 4F_v(d_v)=S_v$ for every $a\in[d_v,0]$.
Finally, by Lemma~\ref{lem:Wprops}(e) we have
\[
W_{v}(s)\ \le\ \frac{2-v^{2}}{4}\,s^2(s+2)^2\ \le\ (2-v^{2})\,s^2,
\qquad s\in[d_v,0].
\]
Combining this inequality with \eqref{eq:defua} and integrating on $[0,x]$,
the evenness of $u_a$ gives the decay estimate
\begin{equation}\label{eq:uadecay}
|u_a(x)|\ \ge\ |a|\,e^{-\sqrt{2-v^{2}}|x|},\qquad x\in\mathbb{R}.
\end{equation}

\subsection{A lemma on weak convergence and finite measures.}\label{subsec:weakconv}

The following lemma  states that a finite measure is not seen
in the weak limit of a sequence tending weakly to zero in $H^1(\mathbb{R})$. Its proof is elementary, but we include it for the convenience of the reader.
\begin{lemma}\label{lem:cross}
If $w_{n}\rightharpoonup0$ in
$H^{1}(\mathbb{R})$, then:
\begin{enumerate}
\item[\textup{(a)}] $w_{n}\to0$ uniformly on compact sets;
\item[\textup{(b)}] $\displaystyle\lim_{n\to\infty}\int_{\mathbb{R}}|z|\,|w_{n}|\,dx=0$ for
every $z\in L^{2}(\mathbb{R})$;
\item[\textup{(c)}] $\displaystyle\lim_{n\to\infty}\int_{\mathbb{R}}|w_{n}|\,d\mu=0$ for
every positive and finite Borel measure $\mu$ on $\mathbb{R}$.
\end{enumerate}
\end{lemma}
\begin{proof} Assertion (a) is standard.

(b) Let $\varepsilon>0$ and set $\Lambda:=\sup_{n}\lVert w_{n}\rVert_{L^{2}(\mathbb{R})}$,
which is finite. Choose $R>0$ such that
$\lVert z\rVert_{L^{2}(\{|x|>R\})}\le\varepsilon/(2\Lambda)$. Then
\[
\int_{\mathbb{R}}|z|\,|w_{n}|\,dx
\le\lVert w_{n}\rVert_{L^{\infty}(-R,R)}\sqrt{2R}\,\lVert z\rVert_{L^{2}(\mathbb{R})}
+\lVert z\rVert_{L^{2}(\{|x|>R\})}\Lambda ,
\]
where the second term is at most $\varepsilon/2$ and the first one is smaller than
$\varepsilon/2$ for $n$ large, by (a).

(c) The argument is identical, using now the finiteness of $\mu$. By the embedding
$H^1(\mathbb{R})\hookrightarrow L^\infty(\mathbb{R})$, the quantity
$\Lambda':=\sup_{n}\lVert w_{n}\rVert_{L^{\infty}(\mathbb{R})}$ is finite. Given
$\varepsilon>0$, choose $R>0$ with
$\mu(\mathbb{R}\setminus[-R,R])\le\varepsilon/(2\Lambda')$. Then
\[
\int_{\mathbb{R}}|w_{n}|\,d\mu
\le\lVert w_{n}\rVert_{L^{\infty}(-R,R)}\,\mu([-R,R])
+\Lambda'\,\mu(\mathbb{R}\setminus[-R,R]),
\]
and the first term tends to $0$ by (a).
\end{proof}

\section{Properties of the solutions}
\label{sec:properties}

In this section we use several standard results on functions of bounded variation and measure theory. Since our one-dimensional setting is particularly simple, we
include all the proofs for the sake of self-containment. For a more comprehensive treatment
of functions of bounded variation, we refer the reader to { the book of Ambrosio,
Fusco and Pallara \cite{AmbrosioFuscoPallara2000}.}

We will use the notation
\begin{equation}\label{eq:indicator}
\chi_{x_0}^{x}:=
\left\{
\begin{array}{rl}
\chi_{(x_0,x]} & \text{if }x_0<x,\\[2pt]
-\chi_{(x,x_0]} & \text{if }x<x_0,
\end{array}
\right.
\end{equation}
where $\chi_A$ denotes the indicator function of a set $A$, and
$\chi_{x_0}^{x_0}:=0$. This notation is convenient because the $\mu$-measure
of a point may be positive, so that integrals over intervals with respect to
$\mu$ depend on whether the end-points are included. We use intervals of the
form $(x_0,x]$, open on the left and closed on the right: then the function
$x\mapsto\int_{\mathbb{R}}\chi_{x_0}^{x}\,f\,d\mu$ is right-continuous for
every bounded Borel function $f$, with a jump equal to $f(x)\,\mu(\{x\})$ at
each atom $x$ of $\mu$. This will give a right-continuous representative of
$u'$ (see Lemma~\ref{lem:regdecay} and Remark~\ref{rem:regdecay}).

\subsection{Regularity.}

\begin{lemma}\label{lem:regdecay}
If $u\in X$ is a solution to \eqref{eq:mainequation} and $x_0\in\mathbb{R}$, then there exists $c\in\mathbb{R}$ such that
\begin{equation*}\label{eq:uprime}
u'(x)=c+\frac12\int_{x_0}^x W_{v}'(u(y))\,dy
+\int_{\mathbb{R}}\chi_{x_0}^{x}(y)\,(1+u(y))\,d\mu(y) \quad \text{ for a.e. }x\in\mathbb{R} .
\end{equation*}
Moreover, $u'(\pm\infty)=0$ and $u'(x)-u'(x^-)=\mu(\{x\})\,(1+u(x))$ for every $x\in\mathbb{R}$, so that $u'$ is continuous at every $x\in\mathbb{R}$ such that $\mu(\{x\})=0$.
\end{lemma}

\begin{remark}\label{rem:regdecay}
As a consequence, the right-hand side of  the identity in Lemma~\ref{lem:regdecay} defines a right-continuous representative of $u'$, which also admits left limits $u'(x^-)$ at every point $x\in\mathbb{R}$. Throughout the paper, $u'$ always denotes this representative, so that $c=u'(x_0)$ in the identity.
\end{remark}

\begin{proof}[Proof of Lemma~\ref{lem:regdecay}]
By the embedding $H^1(\mathbb{R})\hookrightarrow C_0(\mathbb{R})$, $u$ is continuous and tends to $0$ at $\pm\infty$. Thus, since $\inf_{\mathbb{R}}u>-1$ by definition of $X$, the range $u(\mathbb{R})$ is contained in the compact interval $[\inf_{\mathbb{R}}u,\sup_{\mathbb{R}}u]\subset(-1,\infty)$. Hence the function $W_{v}'(u)$ is bounded, and $(1+u)\mu$ is a finite positive measure.  Therefore
\[
\nu:=W_{v}'(u)\,dx+2(1+u)\,\mu
\]
is a locally finite signed Borel measure, and \eqref{eq:mainequation} reads $2u''=\nu$ in $\mathcal D'(\mathbb{R})$. Fix $x_0\in\mathbb{R}$ and set
\[
g(x):=\frac12\int_{\mathbb{R}}\chi_{x_0}^{x}(y)\,d\nu(y),\qquad x\in\mathbb{R}.
\]
The function $g$ is locally bounded and, by the dominated convergence theorem, it is right-continuous and has left limits at every point, with
\begin{equation}\label{eq:leftlimits}
g(x)-g(x^-)=\tfrac12\,\nu(\{x\})=(1+u(x))\,\mu(\{x\}),\qquad x\in\mathbb{R},
\end{equation}
because the absolutely continuous part of $\nu$ has no atoms.

Let us check that $2g'=\nu$ in $\mathcal D'(\mathbb{R})$. Let $\phi\in C_c^\infty(\mathbb{R})$. For every $y\in\mathbb{R}$ we have $\int_{\mathbb{R}}\chi_{x_0}^{x}(y)\,\phi'(x)\,dx=-\phi(y)$: if $y>x_0$, the integrand equals $\phi'(x)$ for $x\ge y$ and vanishes otherwise, while if $y\le x_0$ it equals $-\phi'(x)$ for $x<y$ and vanishes otherwise. Since $\phi'$ has compact support and $\nu$ is locally finite, Fubini's theorem applies and gives
\[
\int_{\mathbb{R}}g\,\phi'\,dx=\frac12\int_{\mathbb{R}}\Big(\int_{\mathbb{R}}\chi_{x_0}^{x}(y)\,\phi'(x)\,dx\Big)d\nu(y)=-\frac12\int_{\mathbb{R}}\phi\,d\nu .
\]
Therefore $(u'-g)'=0$ in $\mathcal D'(\mathbb{R})$, and $u'=g+C$ almost everywhere for some constant $C\in\mathbb{R}$. This proves the first part of the lemma  with $c=C$, and the function $g+C$ is a right-continuous representative of $u'$ with left limits; since $g(x_0)=0$, its value at $x_0$ is $C$, that is, $c=u'(x_0)$. Finally, \eqref{eq:leftlimits} gives $u'(x)-u'(x^-)=\mu(\{x\})(1+u(x))$.

It remains to prove that $u'(\pm\infty)=0$. By the identity that has already been proven,
$u'=u'(x_0)+g_1+g_2$, where
\[
g_1(x):=\frac12\int_{x_0}^{x}W_{v}'(u(y))\,dy,\qquad g_2(x):=\int_{\mathbb{R}}\chi_{x_0}^{x}(y)\,(1+u(y))\,d\mu(y).
\]
The function $g_1$ is Lipschitz, with some constant $L>0$, and $g_2$ is nondecreasing and bounded, so that the limit $g_2(+\infty)$ exists. Assume, by contradiction, that there are $\varepsilon>0$ and $x_n\to+\infty$ with $|u'(x_n)|\ge2\varepsilon$, and let $\eta:=\varepsilon/(2L)$. For every $x\in[x_n,x_n+\eta]$ we have
\[
|u'(x)-u'(x_n)|\le L\eta+g_2(+\infty)-g_2(x_n)<\varepsilon
\]
if $n$ is large enough, so that $|u'|\ge\varepsilon$ on $[x_n,x_n+\eta]$. Passing to a subsequence with $x_{n+1}>x_n+\eta$, these intervals are pairwise disjoint, which contradicts $u'\in L^2(\mathbb{R})$. Hence $u'(+\infty)=0$, and $u'(-\infty)=0$ is proved in the same way.
\end{proof}

\begin{lemma}\label{lem:FTCuprime}
Let $a<b$. If $u\in X$ is a solution to \eqref{eq:mainequation}, then the right-continuous representative  of $u'$ given by Remark~\ref{rem:regdecay} satisfies
\begin{equation*}\label{eq:incrementuprime2}
u'(b)^2-u'(a)^2=W_{v}(u(b))-W_{v}(u(a))+\int_{(a,b]}\big(u'(y)+u'(y^-)\big)(1+u(y))\,d\mu(y).
\end{equation*}
\end{lemma}

\begin{remark}
By \eqref{eq:mainequation}, if  $u$ were smooth on $[a,b]$, then the right-hand side of the identity in Lemma~\ref{lem:FTCuprime} would be $\int_a^b W_{v}'(u)u'\,dx+2\int_{(a,b]}u'(1+u)\,d\mu=2\int_a^bu'u''\,dx$, so that Lemma~\ref{lem:FTCuprime} is a nonsmooth version of the fundamental theorem of calculus for $(u')^2$. At an atom $x$ of $\mu$, the jump of $(u')^2$ is $\big(u'(x)+u'(x^-)\big)\big(u'(x)-u'(x^-)\big)=\big(u'(x)+u'(x^-)\big)(1+u(x))\mu(\{x\})$, which explains the factor $u'(y)+u'(y^-)$.
\end{remark}

\begin{proof}[Proof of Lemma  \ref{lem:FTCuprime}]
Let $\nu:=(1+u)\mu$, which is a finite positive measure. By Lemma~\ref{lem:regdecay}  with $x_0=a$, for $x\in[a,b]$ we have
\[
u'(x)=p(x)+q(x),\qquad u'(x^-)=p(x)+q(x^-),
\]
where
\[
p(x):=u'(a)+\frac12\int_a^x W_{v}'(u(y))\,dy,\qquad q(x):=\nu((a,x]).
\]
Thus $p\in C^1([a,b])$ with $p'=\frac12W_{v}'(u)$, and $q$ is nondecreasing and right-continuous, with $q(a)=0$, $q(x^-)=\nu((a,x))$ and $q(x)-q(x^-)=\nu(\{x\})$. We compute the increment between $a$ and $b$ of each term in $(u')^2=p^2+2pq+q^2$.

First, observe that $p(b)^2-p(a)^2=\int_a^b2pp'\,dx$.  Second, we also observe that
writing $p(y)=p(a)+\int_a^yp'(x)\,dx$ and applying Fubini's theorem,
\[
\int_{(a,b]}p\,d\nu=p(a)\,q(b)+\int_a^bp'(x)\,\nu((x,b])\,dx=p(a)\,q(b)+\int_a^bp'(x)\big(q(b)-q(x)\big)dx,
\]
we obtain
\begin{equation*}\label{eq:expansion2}
p(b)q(b)=\int_a^bp'q\,dx+\int_{(a,b]}p\,d\nu .
\end{equation*}
 Third,  note that
 $q(b)^2=(\nu\otimes\nu)\big((a,b]^2\big)$. Thus,   splitting the square into $\{s<t\}$, $\{s>t\}$ and the diagonal $\{s=t\}$, Fubini's theorem gives
\[
(\nu\otimes\nu)(\{s<t\})=(\nu\otimes\nu)(\{s>t\})=\int_{(a,b]}\nu((a,t))\,d\nu(t)=\int_{(a,b]}q(t^-)\,d\nu(t),
\]
\[
(\nu\otimes\nu)(\{s=t\})=\int_{(a,b]}\nu(\{t\})\,d\nu(t)=\int_{(a,b]}\big(q(t)-q(t^-)\big)\,d\nu(t),
\]
from which,  adding the two identities,
we obtain
\begin{equation*}\label{eq:expansion3}
q(b)^2=\int_{(a,b]}\big(q(y)+q(y^-)\big)\,d\nu(y).
\end{equation*}

Since $q(a)=0$, adding  the three  observations  we obtain
\begin{align*}
u'(b)^2-u'(a)^2&=\int_a^b2(p+q)\,p'\,dx+\int_{(a,b]}\big(2p+q+q^-\big)\,d\nu\\
&=\int_a^bu'\,W_{v}'(u)\,dx+\int_{(a,b]}\big(u'(y)+u'(y^-)\big)(1+u(y))\,d\mu(y).
\end{align*}
Finally, $W_{v}\circ u$ is absolutely continuous, with derivative $W_{v}'(u)u'$ almost everywhere, so $\int_a^bu'W_{v}'(u)\,dx=W_{v}(u(b))-W_{v}(u(a))$,
and the proof of the lemma is concluded.
\end{proof}

\begin{lemma}\label{lem:Philemma}
If $u\in X$ is a  solution to \eqref{eq:mainequation}, then the right-continuous representative of $u'$ given by Remark~\ref{rem:regdecay}  satisfies
\begin{enumerate}[label=(\alph*)]
\item $u'(x)^2\leq W_{v}(u(x))$, provided that $u'(x)<0$;
\item $u'(x^-)^2\leq W_{v}(u(x))$, provided that $u'(x^-)>0$.
\end{enumerate}
\end{lemma}

\begin{proof}
Let
\[
\Phi(x):=u'(x)^2-W_{v}(u(x)),\qquad x\in\mathbb{R}.
\]
By Lemma~\ref{lem:FTCuprime}, for $a<b$,
\begin{equation}\label{eq:Phimono}
\Phi(b)-\Phi(a)=\int_{(a,b]}\big(u'(y)+u'(y^-)\big)(1+u(y))\,d\mu(y).
\end{equation}
Moreover, $\Phi(x)\to0$ as $x\to\pm\infty$, because $u'(\pm\infty)=0$, $u(\pm\infty)=0$ and $W_{v}(0)=0$.

To prove (a), fix $b\in\mathbb{R}$ with $u'(b)<0$ and let $A:=\{y<b:\ u'(y)>0\}$. If $A=\emptyset$, then $u'\le0$ on $(-\infty,b]$, hence also $u'(y^-)\le0$ for $y\le b$, and \eqref{eq:Phimono} gives $\Phi(b)\le\Phi(a)$ for every $a<b$; letting $a\to-\infty$ we get $\Phi(b)\le0$, which is (a).

Suppose now that $A\neq\emptyset$ and let $a:=\sup A$. By Remark~\ref{rem:regdecay}, $u'(b^-)=u'(b)-\mu(\{b\})(1+u(b))\le u'(b)<0$, so $u'<0$ on a left neighborhood of $b$ and $a<b$. By definition of $a$, we have $u'\le0$ on $(a,b]$, and hence $u'(y^-)\le0$ for every $y\in(a,b]$; thus \eqref{eq:Phimono} yields $\Phi(b)\le\Phi(a)$. Let us show that $u'(a)=0$. If $u'(a)>0$, then, by right-continuity, $u'>0$ on a right neighborhood of $a$, contradicting the definition of $a$; hence $u'(a)\le0$ and $a\notin A$. Thus there are $y_n\in A$ with $y_n\nearrow a$, and $u'(a^-)=\lim_nu'(y_n)\ge0$. Since $u'(a)-u'(a^-)=\mu(\{a\})(1+u(a))\ge0$, we conclude $u'(a)=0$. Consequently,
\[
\Phi(b)\le\Phi(a)=-W_{v}(u(a)).
\]
Assume, by contradiction, that $\Phi(b)>0$. Then $W_{v}(u(a))<0$, that is, $u(a)<d_v$. By continuity, $u<d_v$ on some interval $(a,a+\eta)\subset(a,b)$, where $W_{v}'(u)>0$ by Lemma~\ref{lem:Wprops}(b). By
Lemma~\ref{lem:regdecay} with $x_0=a$, for $y\in(a,a+\eta)$,
\[
u'(y)=\frac12\int_a^y W_{v}'(u(z))\,dz+\int_{\mathbb{R}}\chi_a^y(z)\,(1+u(z))\,d\mu(z)>0,
\]
which contradicts $u'\le0$ on $(a,b]$. Therefore $\Phi(b)\le0$, which is (a).

To prove (b), let $\tilde u(x):=u(-x)$. Then $\tilde u\in X$ solves \eqref{eq:mainequation} with $\mu$ replaced by the reflected measure $\tilde\mu(A):=\mu(-A)$, and $\tilde u'(x)=-u'((-x)^-)$ for every $x\in\mathbb{R}$. If $u'(x^-)>0$, then $\tilde u'(-x)=-u'(x^-)<0$, and (a) applied to $\tilde u$ gives $u'(x^-)^2=\tilde u'(-x)^2\le W_{v}(\tilde u(-x))=W_{v}(u(x))$.
\end{proof}

\subsection{Proof of Theorem~\ref{thm:lowerbound}.}

{{We prove Theorem~\ref{thm:lowerbound}, which} confines every solution to the interval $[{d_v},0]$, where $W_{v}\ge0$. For $\mu=0$, both bounds are sharp: the upper one is attained by the trivial solution, and the lower one by
the dark soliton $u_v^{\infty}$.}

\begin{proof}[Proof of Theorem~\ref{thm:lowerbound}]
{We first prove the upper bound. Arguing by contradiction, assume that the open set
$\{u>0\}$ is not empty and let $I=(a,b)$, with $-\infty\le a<b\le\infty$, be one of its
connected components. If $a>-\infty$ then $u(a)=0$, while $u(x)\to0$ as $x\to-\infty$ when
$a=-\infty$, because $u\in H^1(\mathbb{R})$; similarly at $b$. By Lemma~\ref{lem:Wprops}(b)
we have $W_{v}'(u)>0$ on $I$, which together with $u+1>1$ on $I$ and $\mu\ge0$ implies, by
\eqref{eq:mainequation}, that the measure $u''$ is positive. Hence $u$ is convex and positive on $I$
while vanishing at both end-points, a contradiction. Therefore $u\le0$.}

To prove the lower bound in \eqref{eq:bound-u}, suppose by contradiction that
$u(x_0)<{d_v}$ for some $x_0\in\mathbb{R}$, and let $(a,b)$ be the connected component of the
open set $\{u<{d_v}\}$ containing $x_0$. Since $u(\pm\infty)=0$, it follows that $(a,b)$ is
bounded, with $u(a)=u(b)={d_v}$. Since $u(a)={d_v}$ and $u<{d_v}$ on $(a,b)$, there must be
some $y\in(a,b)$ with $u'(y)<0$. Thus, Lemma~\ref{lem:Philemma}(a) implies that
$W_{v}(u(y))\geq u'(y)^2>0$, so $u(y)\geq {d_v}$ by Lemma~\ref{lem:Wprops}(a). This contradicts that $y\in(a,b)$. Hence
\eqref{eq:bound-u} holds.

To prove \eqref{eq:bound-uprime}, let us fix $x\in\mathbb{R}$. Bearing in mind
\eqref{eq:bound-u}, we have $W_{v}(u(x))\geq0$. Therefore, \eqref{eq:bound-uprime} holds
directly if $u'(x)=0$. On the other hand, if $u'(x)<0$, then Lemma~\ref{lem:Philemma}(a)
implies \eqref{eq:bound-uprime}. Finally, if $u'(x)>0$, then $u'(y^-)>0$ for $y>x$ close
to $x$, so Lemma~\ref{lem:Philemma}(b) implies $u'(y^-)^2\leq W_{v}(u(y))$. Letting $y\searrow x$ gives
again \eqref{eq:bound-uprime}.
\end{proof}

\subsection{Proof of Corollary~\ref{thm:nonexist}.}

\begin{proof}[{Proof of Corollary~\ref{thm:nonexist}}]

Let $u$ be a solution to \eqref{eq:mainequation} and let $w:=-u$. Denote
$\sigma:=\tfrac12\bigl(W_{v}'(u)-2(2-v^{2})u\bigr)$ and rewrite
\eqref{eq:mainequation} as
\[
-w''+(2-v^{2}) w=\sigma+(1+u)\mu=:\nu .
\]
By Lemma~\ref{lem:Wprops}(c) and \eqref{eq:bound-u}, it follows that
$0\le\sigma\le\tfrac12C_v u^2\in L^1(\mathbb{R})$, so $\nu$ is a finite positive measure.
Consider  the Green's function $G(x)$  of the operator $-\partial_{xx}+(2-v^{2})$; i.e., $G(x)=\frac{e^{-\sqrt{2-v^{2}}|x|}}{2\sqrt{2-v^{2}}}$. Recall that  the convolution
$G*\nu$ is a bounded solution to $-y''+(2-v^{2})y=\nu$ in $\mathcal D'(\mathbb{R})$
that vanishes at infinity. Hence, since $w$ is also bounded and vanishes at infinity, and the only bounded solution to $-y''+(2-v^{2})y=0$ is $y\equiv0$, $G*\nu=w=-u$.
Thus, bearing in mind that $u\geq {d_v}$ and $\sigma\geq0$, it follows
\[
\frac{v}{2\sqrt2\,\sqrt{2-v^{2}}}\int_{\mathbb{R}} e^{-\sqrt{2-v^{2}}|x-y|}\,d\mu(y)
\le (G*\nu)(x)=-u(x)\le -d_v,
\]
which is \eqref{eq:necessary}.

To prove the nonexistence result,  observe that
\eqref{eq:necessary} holds for $v$ close to $0$, since its left-hand side is bounded by $\| \mu \|$ and its right-hand side tends to $+\infty$ as $v\searrow0$. Hence,
the set of all $v\in(0,\sqrt2)$ such that  \eqref{eq:necessary} holds is not empty.
On the other hand,
as $v\nearrow\sqrt2$
 the right-hand side of \eqref{eq:necessary} tends to $0$, while the left-hand side increases to
$\| \mu \| >0$. Hence, \eqref{eq:necessary} fails for $v$ close to $\sqrt2$, which proves that
\[
\bar v:=\sup\big\{v\in(0,\sqrt2):\ \text{\eqref{eq:necessary} holds}\big\} \in(0,\sqrt2).
\]
By the definition of $\bar v$, \eqref{eq:necessary} fails, and hence \eqref{eq:mainequation} has no solution in $X$, for every $v\in(\bar v,\sqrt2)$.
\end{proof}

We end this section with an example in the supersonic regime. Notice that equation \eqref{eq:mainequation} and the potential $W_v$ in \eqref{eq:W} make sense for every $v>0$. The example
shows that, for $v>\sqrt2$, \eqref{eq:mainequation} may have solutions in $X$
even if $\mu$ has a bounded density with compact support. Solutions of this kind were already observed in the physical literature, see
\cite[Section~3.3]{Pavloff}. In dimension $N\ge2$, Tarquini \cite[Chapitre~2, Th\'eor\`eme~6]{Tarquini} proved that, if the potential $U$ is smooth, nonnegative, compactly supported and satisfies $x\cdot\nabla U(x)\le0$ for every $x\in\R^N$, then there are no finite energy solutions with velocity $\sqrt2<v<\sqrt{2N}$ (see also \cite[Section~5.2]{BGS}); notice that this range of velocities is empty for $N=1$.

\begin{example}[a solution at a supersonic velocity]\label{ex:supersonic}
Let $v>\sqrt2$ and $\omega:=\sqrt{v^2-2}$. For $\varepsilon\in\big(0,\frac12\big]$,
consider the function
\[
u_\varepsilon(x):=
\begin{cases}
\varepsilon\big(1+\cos(\omega x)\big),&\text{if }|x|\le\frac{\pi}{\omega},\\[4pt]
0,&\text{if }|x|>\frac{\pi}{\omega},
\end{cases}
\]
which is nonnegative, compactly supported, of class $C^1$ and has a bounded second derivative. In
particular, $u_\varepsilon\in X$. Let
\[
V_\varepsilon:=\frac{2u_\varepsilon''-W_v'(u_\varepsilon)}{2(1+u_\varepsilon)},
\]
so that $u_\varepsilon$ solves \eqref{eq:mainequation} with
$\mu=V_\varepsilon\,dx$. Since $W_v'(0)=0$, the function $V_\varepsilon$ is
bounded and vanishes outside $\big[-\frac\pi\omega,\frac\pi\omega\big]$. We
claim that $V_\varepsilon>0$ in $\big(-\frac\pi\omega,\frac\pi\omega\big)$ if
$\varepsilon$ is small enough. Indeed, since $W_v'(0)=0$ and
$W_v''(0)=2(2-v^2)=-2\omega^2$, there exists $C>0$, depending only on $v$,
such that
\[
\big|W_v'(s)+2\omega^2s\big|\le Cs^2\qquad\text{for every }s\in[0,1].
\]
As $u_\varepsilon''+\omega^2u_\varepsilon=\varepsilon\omega^2$ and
$0\le u_\varepsilon\le2\varepsilon\le1$ in
$\big(-\frac\pi\omega,\frac\pi\omega\big)$, we get
\[
2u_\varepsilon''-W_v'(u_\varepsilon)
\ \ge\ 2\big(u_\varepsilon''+\omega^2u_\varepsilon\big)-Cu_\varepsilon^2
\ \ge\ 2\varepsilon\big(\omega^2-2C\varepsilon\big)
\]
in that interval, which is positive if $\varepsilon<\frac{\omega^2}{2C}$.
For such $\varepsilon$, the measure $\mu=V_\varepsilon\,dx$ is nontrivial,
positive and finite, and $u_\varepsilon\in X$ is a nontrivial solution to
\eqref{eq:mainequation}.
\end{example}

\section{The functional framework}
\label{sec:marco}

\subsection{Properties of the action \texorpdfstring{$J_v$}{Jv}.}

The following is an elementary but fundamental property of the functional.

\begin{proposition}\label{prop:negative_part}
If $u\in X$, then $u^-:=\min\{u,0\}\in X$ and $J_v(u^-)\leq J_v(u)$.
\end{proposition}
\begin{proof}
We clearly have $u^-\in X$ whenever $u\in X$. In addition, $u^-=u$ on $\{u<0\}$, while on $\{u\ge0\}$ we have $u^-=0$, $(u^-)'=0$ a.e.\ and $W_v(u^-)=0\le W_v(u)$, by Lemma~\ref{lem:Wprops}(a). Hence we have the inequality
\[
((u^-)')^2+W_v(u^-)\le(u')^2+W_v(u)
\]
for a.e. $x\in\mathbb{R}$.
Moreover, since $\mu$ is nonnegative and $s\mapsto s(s+2)$ is increasing on $[-1,\infty)$, it also follows that
$\int_\mathbb{R}u(u+2)\,d\mu\geq \int_\mathbb{R}u^-(u^-+2)\,d\mu$.
Adding up these inequalities, we deduce that $J_v(u^-)\leq J_v(u)$ and the proof is concluded.
\end{proof}

We shall use the functional
\begin{equation}\label{eq:defB}
B(u):=\int_{\mathbb{R}}\frac{u^2(u+2)^2}{4(u+1)^2}\,dx\in[0,+\infty],
\qquad u\in H^1(\mathbb{R}),
\end{equation}
where the integrand is understood as $+\infty$ at the points where $u=-1$.

Since $W_v(s)=\frac12s^2(s+2)^2-v^2\,\frac{s^2(s+2)^2}{4(s+1)^2}$, the action can be written as
\begin{equation}\label{eq:JvB}
J_v(u)=\int_{\mathbb{R}}(u')^2dx+\frac12\int_{\mathbb{R}}u^2(u+2)^2dx+\int_{\mathbb{R}}u(u+2)\,d\mu-v^2B(u),\qquad u\in X,
\end{equation}
so that the velocity enters $J_v$ only through $B$.

The functional $B$ characterizes the set $X$ inside $H^1(\mathbb{R})$,
in a quantitative way
that will be used to ensure that every Palais--Smale sequence at the mountain pass level $c(v)$, introduced in Section~\ref{sec:mountainpass}, stays uniformly away from the singularity of $W_{v}$ at $-1$, and that the mountain pass theorem in open sets used in Section~\ref{subsec:secondsol} can be applied.

\begin{lemma}\label{lem: energia finita}
\begin{enumerate}[label=(\alph*)]
\item (\cite[Lemma~3.7]{DeLaireLopezMartinez}) For each $R>0$ there exists $\delta\in(0,1)$ such that
$-1+\delta\leq u$ in $\mathbb{R}$
for every $u\in H^1(\mathbb{R})$ with
$\|u\|_{H^1(\mathbb{R})}+B(u)\leq R$.
In particular, if $u\in H^1(\mathbb{R})$, then $B(u)<+\infty$ if and only if $u\in X$.
\item For every $R>0$ and $\ell\in\mathbb{R}$ there exists $\delta\in(0,1)$ such that
$u\ge-1+\delta$ in $\mathbb{R}$, and hence
$\operatorname{dist}\big(u,H^1(\mathbb{R})\setminus X\big)\ge\sqrt2\,\delta$, for every
$u\in X$ with $\|u\|_{H^1(\mathbb{R})}\le R$ and $J_v(u)\ge\ell$.
\end{enumerate}
\end{lemma}

\begin{proof}
Part (a) is \cite[Lemma~3.7]{DeLaireLopezMartinez}. To prove (b), let $u\in X$ with $\|u\|_{H^1(\mathbb{R})}\le R$. As
$\|u\|_{L^\infty(\mathbb{R})}\le\frac1{\sqrt2}R$, the sum of the first three
terms in the right-hand side of \eqref{eq:JvB} is bounded from above by a constant $C_R$ depending only on $R$ and
$\|\mu\|$. Hence, if $J_v(u)\ge\ell$, then $B(u)\le(C_R-\ell)/v^2$ (in particular, there is no such $u$ if $\ell>C_R$), and the
first assertion of (b) follows from (a). For the distance, if $w\in H^1(\mathbb{R})\setminus X$, then $w(x_0)\le-1$ for
some $x_0\in\mathbb{R}$, since $w$ is continuous and tends to $0$ at $\pm\infty$, and thus $\|u-w\|_{H^1(\mathbb{R})}\ge\sqrt2\,\|u-w\|_{L^\infty(\mathbb{R})}\ge\sqrt2\,(u(x_0)-w(x_0))\ge\sqrt2\,\delta$.
\end{proof}
\begin{remark}\label{rem:Jv-boundary}
As a consequence of Lemma~\ref{lem: energia finita}(b), $J_v$ tends to
$-\infty$ along bounded sequences approaching the boundary of $X$: if
$(u_n)\subset X$ is bounded in $H^1(\mathbb{R})$ and
$\inf_{\mathbb{R}}u_n\to-1$, then $J_v(u_n)\to-\infty$.
\end{remark}

For every $a\in(-1,0]$ we denote
\[
\mathcal{I}_{a}:=\left\{u\in H^1(\mathbb{R})\, :\, u\leq 0 \text{ and } \inf_{\mathbb{R}}u=a\right\}.
\]
The level ${d_v}$ separates the values of $a$ for which the action is
coercive on $\mathcal I_a$ from those for which it is unbounded from below; this is the
analytic counterpart of the sign of $W_{v}$ stated in Lemma~\ref{lem:Wprops}(a).

\begin{lemma}\label{lem: Evproperties}
Let $a\in(-1,0)$. If $a\geq {d_v}$, then the restriction of $J_v$ to $\mathcal{I}_a$ satisfies the inequality
\begin{equation}\label{1*mia}
J_v(u)\geq \int_{\mathbb{R}}(u')^2dx
+\left( \frac{1}{2} - \frac{v^2}{4(a+1)^2}\right) \left(1+\frac{v}{\sqrt{2}}\right)^2\int_{\mathbb{R}}u^2dx+a(a+2)\|\mu\|,
\end{equation}
 for every   $u\in\mathcal{I}_a$.
Moreover, the restriction of $J_v$ to $\mathcal{I}_a$ is
bounded from below if and only if $a\geq {d_v}$, and coercive if and only if
$a>{d_v}$.
\end{lemma}

\begin{proof}
Let $a\geq {d_v}$ and fix $u\in \mathcal{I}_a$. First, since
$u\in\mathcal{I}_a$, we have $u(x)+2\geq a+2\geq 1+\frac{v}{\sqrt{2}}$, and thus
$(u(x)+2)^2\geq\left(1+\frac{v}{\sqrt{2}}\right)^2$ for every $x\in\mathbb R$. In addition,
using also that the function $g(s)=2-\frac{v^2}{(s+1)^2}$ is strictly increasing on
$(-1,+\infty)$, we get
\[
2-\frac{v^2}{(u(x)+1)^2}\geq 2-\frac{v^2}{(a+1)^2}\ge0.
\]
By using these lower bounds, we obtain from the definition \eqref{eq:W} of $W_{v}$ that
$W_{v}(u)\geq \left( \frac{1}{2} - \frac{v^2}{4(a+1)^2}\right) \left(1+\frac{v}{\sqrt{2}}\right)^2 u^2 $ and thus
\[
\int_\mathbb{R}W_{v}(u)\,dx\geq \left( \frac{1}{2} - \frac{v^2}{4(a+1)^2}\right)  \left(1+\frac{v}{\sqrt{2}}\right)^2
\int_\mathbb{R}u^2dx ,
\]
which, combined with $\int_{\mathbb{R}}u(u+2)\,d\mu\geq a(a+2)\|\mu\|$, gives \eqref{1*mia} and
in particular $J_v$ is bounded from below on $\mathcal{I}_a$.

Observe that $\left( \frac{1}{2} - \frac{v^2}{4(a+1)^2}\right) >0$ provided that $a>d_v$. Therefore,
taking $C=\min\left\{1,\left( \frac{1}{2} - \frac{v^2}{4(a+1)^2}\right)\left(1+\frac{v}{\sqrt{2}}\right)^2 \right\}>0$, we conclude
from \eqref{1*mia} that
\[
J_v(u)\geq C\|u\|_{H^1(\mathbb{R})}^2+a(a+2)\|\mu\|,\qquad \text{for every } u\in\mathcal{I}_a,
\]
so that $J_v(u)\to+\infty$ as $\|u\|_{H^1(\mathbb{R})}\to+\infty$, showing that the
functional is coercive in this case.

Conversely, for $-1<a\leq {d_v}$ we consider the sequence of functions
$(u_n)_{n\in\mathbb{N}}$ given by $u_n(x)= a \,\zeta_n(x)$,  where
\[
\zeta_n(x)=\begin{cases}
0, &\text{if }x\leq-n-1,\\
x+n+1,&\text{if }-n-1<x<-n,\\
1,&\text{if }-n\leq x\leq n,\\
n+1-x,&\text{if }n<x< n+1,\\
0,&\text{if }n+1\leq x.
\end{cases}
\]
Observe that by construction, $u_n\in H^1(\mathbb{R})$ with $u_n\leq 0$ and
$\inf_\mathbb {R} u_n=a$, that is, $u_n\in\mathcal{I}_a$. Notice that
\[
\int_\mathbb{R}u_n^2dx\geq\int_{-n}^na^2dx=2na^2,
\]
so $\|u_n\|_{H^1(\mathbb{R})}^2\to+\infty$ when $n\to+\infty$.

Now, let us estimate each term of the functional $J_v(u_n)$. First, since $u_n\leq0$ for all
$n\in\mathbb{N}$, we have that $\int_\mathbb{R}u_n(u_n+2)d\mu\leq0$. Using that $|u_n'|$ is
different from zero (and equal to $|a|$) only in $[-n-1,-n]\cup[n,n+1]$ we obtain
$\int_\mathbb{R}(u_n')^2dx=2a^2$ for every $n\in\mathbb{N}$. For the potential term, on each
of the two intervals $[-n-1,-n]$ and $[n,n+1]$ we bound $W_{v}(u_n)$ by $\max_{[a,0]}W_{v}$, while
on $[-n,n]$ we have $u_n=a$ and thus $\int_{-n}^n W_{v}(u_n)\,dx=2n\,W_{v}(a)$. Combining these
estimates,
\[
J_v(u_n)\leq 2a^2+2\max_{[a,0]}W_{v}+2n\,W_{v}(a).
\]
{If $a<{d_v}$ then $W_{v}(a)<0$, so $J_v(u_n)\to-\infty$ and $J_v$ is not bounded from below on
$\mathcal{I}_a$; in particular it is not coercive. If $a={d_v}$ then $W_{v}({d_v})=0$, so the
sequence $(J_v(u_n))_{n\in\mathbb{N}}$ is bounded from above while
$\|u_n\|_{H^1(\mathbb{R})}\to+\infty$, and $J_v$ is not coercive on $\mathcal{I}_{{d_v}}$
either.}
\end{proof}

We close this subsection with two comparison lemmas for $J_v$, which will be
applied in the study of the function $h_v$ and will be essential in
Section~\ref{sec:mountainpass}. Given $w\in H^1(\mathbb{R})$ attaining its infimum at a point $p$,  and given the mirrored tail $u_t$ defined in \eqref{eq:defua}, with $t\in[d_v,0]$, the next two lemmas
estimate the action of $\min\big\{w,u_t(\cdot-p)\big\}$ in terms of $J_v(w)$ and of $t$.
Both estimates are essentially contained in the proof of
\cite[Lemma~5.4]{Maris}, where the functions $\min\big\{w,u_t(\cdot-p)\big\}$
are used to deform a given function without increasing its action. We
begin with the case $t\ge\inf_{\mathbb{R}}w$, in which the mirrored tail does not reach below $w$.

\begin{lemma}\label{lem:shallow}
Let $w\in H^1(\mathbb{R})$ with $w\le0$ and $a':=\inf_{\mathbb{R}}w\in[{d_v},0)$ attained at a
point $p$, and let $t\in[a',0]$. Then $z:=\min\big\{w,u_t(\cdot-p)\big\}$ satisfies $z\in X$,
$z\le w$, $\inf_{\mathbb{R}}z=a'$ and
\[
J_v(z)\ \le\ J_v(w).
\]
\end{lemma}

\begin{proof}
The function $u_t(\cdot-p)$ takes values in $[t,0]\subset[a',0]$, is monotone on each side of
$p$ and satisfies $|u_t'(\cdot-p)|=\sqrt{W_{v}(u_t(\cdot-p))}$. Then $z\in H^1(\mathbb{R})$,
$z\le w$, $z\ge\min\{a',t\}=a'>-1$ and $z(p)=\min\{a',t\}=a'$, so $z\in X$ and
$\inf_{\mathbb{R}}z=a'$. Since $s\mapsto s(s+2)$ is increasing on $[-1,0]$ and $z\le w$, the
measure term does not increase. For the remaining part let
$O:=\{x\in\mathbb{R} : w(x)>u_t(x-p)\}$, so that
$z=u_t(\cdot-p)$ on $O$ and $z=w$ elsewhere. Let $\mathfrak{I}$ be the family of the connected components $I=(x_I,y_I)$ of $O$. Observe that, at the finite end-points of each $I\in\mathfrak{I}$, one has $w=u_t(\cdot-p)$, while at the infinite end-points both functions vanish. Hence
\[
J_v^\infty(z)-J_v^\infty(w)=\sum_{I\in \mathfrak{I}}\Big[\int_I\big(|u_t'(\cdot-p)|^2+W_{v}(u_t(\cdot-p))\big)-\int_I\big(|w'|^2+W_{v}(w)\big)\Big].
\]
Since
$u_t(0)=t\ge a'=w(p)$, the point $p$ does not belong to $O$, so each component lies on one
side of $p$, where $u_t(\cdot-p)$ is monotone. Lemma~\ref{lem:maris22} and its equality case
then give, for every component,
\[
\int_I\big(|u_t'(\cdot-p)|^2+W_{v}(u_t(\cdot-p))\big)=2\big|F_{v}(w(y_I))-F_{v}(w(x_I))\big|\le\int_I\big(|w'|^2+W_{v}(w)\big),
\]
and summing over $I$ yields $J_v^\infty(z)\le J_v^\infty(w)$.
\end{proof}

In the complementary case   $t<\inf w$, the mirrored tail $u_t$ reaches below $w$ and the action does increase; the
next lemma bounds the increase. We state it for a general function $\rho$ satisfying the
hypotheses below, since it will be applied to several functions in the construction of
Proposition~\ref{prop:path}.  For $\rho=u_t(\cdot-p)$ it reduces to the estimate
obtained in \cite[proof of Lemma~5.4]{Maris}.

\begin{lemma}\label{lem:dig}
Let $w\in H^1(\mathbb{R})$ with $w\le0$ and $a':=\inf_{\mathbb{R}}w\in[{d_v},0)$ attained at a
point $p$. Let $\lambda\ge0$ and let $\rho\in H^1(\mathbb{R})$ be continuous with $\rho>-1$
and such that
\begin{enumerate}
\item[(a)] $\rho<a'$ on $[p-\lambda,p+\lambda]$;
\item[(b)] on $(-\infty,p-\lambda]$ and on $[p+\lambda,+\infty)$ the function $\rho$ takes
values in $[{d_v},0]$, is respectively nonincreasing and nondecreasing, and
$|\rho'|=\sqrt{W_{v}(\rho)}$ a.e.
\end{enumerate}
Then $z:=\min\{w,\rho\}$ satisfies $z\in X$, $z\le w$,
$\inf_{\mathbb{R}}z=\inf_{\mathbb{R}}\rho$ and
\begin{equation*}\label{eq:dig}
J_v(z)\ \le\ J_v(w)+J_v^\infty(\rho)-4F_{v}(a').
\end{equation*}
\end{lemma}
\begin{remark}
In particular, taking $\lambda=0$ and $\rho=u_a(\cdot-p)$ with
$a\in[{d_v},a')$, we get  by \eqref{eq:Eua}
\begin{equation}\label{eq:digua}
J_v(z)\ \le\ J_v(w)+4F_{v}(a)-4F_{v}(a').
\end{equation}
\end{remark}

\begin{proof}[Proof of Lemma~\ref{lem:dig}]
It is clear that $z\in X$, $z\le w$ and $\inf_{\mathbb{R}}z=\inf_{\mathbb{R}}\rho$ from (a),
and the measure term does not increase because $z\le w$ and $s\mapsto s(s+2)$ is increasing
on $[-1,\infty)$.

Let $J:=(p-\lambda,p+\lambda)$, empty if $\lambda=0$, and $\widetilde{O}:=\{x\in\mathbb{R} : w(x)>\rho(x)\}\cup J$. By (a),
$\rho\le a'\le w$ on $\overline J$, so $z=\rho$ on $\widetilde{O}$ and $z=w$ on $\mathbb{R}\setminus \widetilde{O}$,
and at every finite boundary point of $\widetilde{O}$ one has $w=\rho$. Hence
\[
J_v^\infty(z)-J_v^\infty(w)=\sum_{I\in \widetilde{\mathfrak{I}}}\Big[\int_I\big(|\rho'|^2+W_{v}(\rho)\big)-\int_I\big(|w'|^2+W_{v}(w)\big)\Big],
\]
where $\widetilde{\mathfrak{I}}$ is the family of  the components of $\widetilde{O}$. Notice that $p\in\widetilde{O}$, since $\rho(p)<a'=w(p)$ by (a). Let $I_0=(x_0,y_0)$ be the component containing
$p$. Every other component lies in $(-\infty,p-\lambda)$ or in $(p+\lambda,+\infty)$, where
by (b) the function $\rho$ is monotone with $|\rho'|=\sqrt{W_{v}(\rho)}$ and values in
$[{d_v},0]$; exactly as in the proof of Lemma~\ref{lem:shallow}, such components do not
increase $J_v^\infty$.

It remains to estimate the contribution of $I_0$. Put $\alpha_1:=w(x_0)=\rho(x_0)$ and
$\alpha_2:=w(y_0)=\rho(y_0)$, with $\alpha_i:=0$ at an infinite end-point. Since
$x_0\le p-\lambda$ and $y_0\ge p+\lambda$, on $(-\infty,x_0)$ and on $(y_0,+\infty)$ the
function $\rho$ is a monotone tail joining $0$ to $\alpha_1$, respectively $\alpha_2$ to
$0$; by the equality case of Lemma~\ref{lem:maris22},
\[
\int_{I_0}\big(|\rho'|^2+W_{v}(\rho)\big)=J_v^\infty(\rho)-2F_{v}(\alpha_1)-2F_{v}(\alpha_2).
\]
On the other hand $w$ takes values in $[a',0]$ and joins $\alpha_1$ to $a'$ on $(x_0,p)$ and
$a'$ to $\alpha_2$ on $(p,y_0)$, so Lemma~\ref{lem:maris22} on each of these two intervals,
together with $a'\le\alpha_i$ and the monotonicity of $F_{v}$, gives
\[
\int_{I_0}\big(|w'|^2+W_{v}(w)\big)\ \ge\ 4F_{v}(a')-2F_{v}(\alpha_1)-2F_{v}(\alpha_2).
\]
Subtracting, the contribution of $I_0$ is at most $J_v^\infty(\rho)-4F_{v}(a')$, which concludes the proof of the lemma.
\end{proof}

\subsection{The function \texorpdfstring{$h_v$}{hv} and its properties.}

Thanks to Lemma~\ref{lem: Evproperties}, we may define
$h_v\colon[{d_v},0]\to\mathbb{R}$ by
\begin{equation}\label{eq:definition h}
h_v(a)=\inf_{u\in\mathcal{I}_a} J_v(u),\qquad \forall a\in[{d_v},0].
\end{equation}
By Proposition~\ref{prop:negative_part}, this definition coincides with the one given in \eqref{defhv}.
This is the key function in the work of Mari\c{s} \cite{Maris}. Its first three properties below were proved in \cite[Lemma~2.3 and Theorem~4.1]{Maris}. We add one more, which describes its dependence on the velocity.

\begin{proposition}\label{prop:propiedades hv}
The function $h_v\colon[{d_v},0]\to\mathbb{R}$ given by
\eqref{eq:definition h} satisfies the following properties:
\begin{enumerate}
\item[(a)] $h_v(a)\geq 4F_{v}(a)+a(a+2)\|\mu\|$, for every $a\in[{d_v},0]$.
\item[(b)] $h_v$ is continuous, $h_v(0)=0$ and $h_v(d_v)=S_v-\frac{2-v^{2}}{2}\,\|\mu\|$.
\item[(c)] There exists $\varepsilon(v)>0$ such that $h_v(a)<0$ for every
$a\in(-\varepsilon(v),0)$.
\item[(d)] If $0<v_1\leq v_2<\sqrt{2}$, then $h_{v_1}(a)\geq h_{v_2}(a)$ for every
$a\in[d_{v_2},0]$.
\end{enumerate}
\end{proposition}

\begin{proof}
As mentioned above, only  (d) requires a proof. For the reader's convenience, let us recall that (a) follows from Lemma~\ref{lem:maris22} applied on each side of a point
where the infimum of $u\in\mathcal{I}_a$ is attained, which gives $J_v^\infty(u)\ge4F_{v}(a)$,
together with $\int_{\mathbb{R}}u(u+2)\,d\mu\ge a(a+2)\|\mu\|$.

To prove (d), observe that
$J_{v_1}(u)-J_{v_2}(u)=(v_2^2-v_1^2)B(u)\ge0$ for every $u\in X$, by \eqref{eq:JvB}. Since the set $\mathcal I_a$ does not depend on the velocity and $[d_{v_2},0]\subset[d_{v_1},0]$, taking the infimum over $\mathcal I_a$ gives $h_{v_1}(a)\ge h_{v_2}(a)$.
\end{proof}

 We conclude this subsection by showing that the infimum in \eqref{eq:definition h} is attained at every level above $d_v$.

\begin{proposition}\label{prop: h min}
For each $a\in(d_v,0]$ there exists $u\in\mathcal{I}_a$ such that
$h_v(a)=J_v(u)$.
\end{proposition}

\begin{proof}
If $a=0$, then $\mathcal I_0=\{0\}$ and
the result is trivial, so let $a\in(d_v,0)$. Let $(u_n)\subset\mathcal I_a$ be a minimizing sequence, $J_v(u_n)\to h_v(a)$. Since $a>d_v$, the restriction of $J_v$ to $\mathcal I_a$ is coercive by Lemma~\ref{lem: Evproperties}, and thus $(u_n)$ is bounded in $H^1(\mathbb{R})$, so, up to a subsequence, $u_n\rightharpoonup u_0$ weakly in $H^1(\mathbb{R})$ and, by Lemma~\ref{lem:cross}(a), locally uniformly in $\mathbb{R}$. In particular $a\le u_0\le0$, which implies that $u_0\in X$.

We first claim that
\[
J_v(u_0)\le\liminf_{n\to\infty}J_v(u_n)=h_v(a).
\]
Indeed, it suffices to observe that
\begin{enumerate}
    \item[1)] $\int_{\mathbb{R}}(u_0')^2\le\liminf_{n\to\infty}\int_{\mathbb{R}}(u_n')^2$ by weak lower semicontinuity;
    \item[2)] $\int_{\mathbb{R}}W_{v}(u_0)\le\liminf_{n\to\infty}\int_{\mathbb{R}}W_{v}(u_n)$ by Fatou's lemma, since $W_{v}\ge0$ on $[a,0]$; and,
    \item[3)] since $|s(s+2)-t(t+2)|\le2|s-t|$ for $s,t\in[-1,0]$, Lemma~\ref{lem:cross}(c) gives $\lim_n \int_{\mathbb{R}}u_n(u_n+2)\,d\mu =\int_{\mathbb{R}}u_0(u_0+2)\,d\mu$.
\end{enumerate}

Let $b:=\inf_{\mathbb{R}}u_0\in[a,0]$. If $b=a$, then $u_0\in\mathcal I_a$ and, by the claim, it is a minimizer. Assume, by contradiction, that $b>a$, and let $x_n$ be such that $u_n(x_n)=a$. Then $|x_n|$ diverges to $\infty$, since otherwise a subsequence would converge to some $\bar x$ with $u_0(\bar x)=a$. Passing to a subsequence, we may assume that $x_n\to+\infty$, the case $x_n\to-\infty$ being analogous. Fix $R>0$, so that $x_n>R$ for $n$ large. Applying Lemma~\ref{lem:maris22} on $(R,x_n)$ and on $(x_n,\infty)$, and bearing in mind that $F_v(0)=0$, we obtain
\[
\int_R^\infty\big((u_n')^2+W_v(u_n)\big)dx\ \ge\ 2\big(F_v(a)-F_v(u_n(R))\big)+2F_v(a).
\]
On the other hand, since $W_v\ge0$ on $[a,0]$ and $F_v\ge0$, we have
\[
\int_{-\infty}^{-R}\big((u_n')^2+W_v(u_n)\big)dx\ge0\ge-2F_v(u_n(-R)).
\]
Moreover, since $|s(s+2)|\le1$ for $s\in[-1,0]$,
\[
\int_{\mathbb{R}}u_n(u_n+2)\,d\mu\ \ge\ \int_{[-R,R]}u_n(u_n+2)\,d\mu-\mu\big(\mathbb{R}\setminus[-R,R]\big).
\]
Adding these three inequalities, letting $n\to\infty$ (by weak lower semicontinuity on $(-R,R)$ and uniform convergence on $[-R,R]$), and then letting $R\to\infty$ (using $u_0(\pm R)\to0$ and $F_{v}(0)=0$), we arrive at
\begin{equation}\label{eq:hmin-split}
h_v(a)\ \ge\ J_v(u_0)+4F_{v}(a).
\end{equation}
If $b<0$, the infimum of $u_0$ is attained at some point $p$, and Lemma~\ref{lem:dig} (see \eqref{eq:digua}), applied with $w=u_0$, $\lambda=0$ and $\rho=u_a(\cdot-p)$, provides $z\in\mathcal I_a$ with $J_v(z)\le J_v(u_0)+4F_{v}(a)-4F_{v}(b)$. Since $F_{v}(b)>0$, \eqref{eq:hmin-split} gives $h_v(a)\le J_v(z)<h_v(a)$, a contradiction. If $b=0$, then $u_0\equiv0$ and \eqref{eq:hmin-split} reads $h_v(a)\ge4F_{v}(a)$. However, $u_a\in\mathcal I_a$ and, by \eqref{eq:uadecay}, $u_a(u_a+2)<0$ on $\mathbb{R}$. Hence, by \eqref{eq:Eua},
\[
h_v(a)\le J_v(u_a)=4F_{v}(a)+\int_{\mathbb{R}}u_a(u_a+2)\,d\mu<4F_{v}(a),
\]
because $\mu\neq0$. This contradiction completes the proof.
\end{proof}

\begin{remark}\label{rem:no-attained}
The restriction $a>d_v$ in Proposition~\ref{prop: h min} cannot be removed: $h_v(d_v)$ is attained if and only if $\supp\mu$ is bounded. Indeed, let $u\in\mathcal I_{d_v}$ and let $p$ be a point where $u(p)=d_v$. Applying Lemma~\ref{lem:maris22} on $(-\infty,p)$ and on $(p,\infty)$, and using that $s\mapsto s(s+2)$ is increasing on $[-1,0]$, we obtain
\[
J_v(u)\ \ge\ 4F_v(d_v)+d_v(d_v+2)\|\mu\|\ =\ h_v(d_v),
\]
where the last equality follows from Proposition~\ref{prop:propiedades hv}(b) observing that $d_v(d_v+2)=\frac{v^2}{2}-1$. Hence $u$ attains $h_v(d_v)$ if and only if both inequalities are equalities, that is, if and only if $u$ is nonincreasing on $(-\infty,p)$ and nondecreasing on $(p,\infty)$, with $|u'|=\sqrt{W_v(u)}$ a.e., and $u=d_v$ on $\supp\mu$. Since $W_v(d_v)=0$, the first condition allows $u$ to remain equal to $d_v$ on an interval, that is, to have a plateau at the level $d_v$, and, by the monotonicity of $u$, the set $\{u=d_v\}$ is such a plateau. This set is bounded, because $u\in H^1(\mathbb{R})$ and $d_v<0$. Therefore, if $h_v(d_v)$ is attained, then $\supp\mu$ is contained in a bounded interval. Conversely, if $\supp\mu\subset[-R,R]$, the function equal to $d_v$ on $[-R,R]$ and to the corresponding tails of $u_v^{\infty}$ outside attains the infimum.
\end{remark}

\section{Existence of a local minimum}
\label{sec:localmin}

 In this section we prove the existence of a local minimum of $J_v$ under a general hypothesis (see \eqref{eq:criterion} below), which is implied by each of the conditions \eqref{hyp:H1} and \eqref{hyp:H2}.
\begin{theorem}\label{prop:criterion}
Let $\bar a\in[d_v,0)$ be such that
\begin{equation}\label{eq:criterion}
h_v(\bar a)>\min_{a\in[\bar a,0]}h_v(a).
\end{equation}
Then $J_v$ has a local minimum $u_1\in X$, which is a solution to \eqref{eq:mainequation} and satisfies
\[
\bar a<\inf_{\mathbb{R}}u_1<0,\qquad
J_v(u_1)=\min_{a\in[\bar a,0]}h_v(a)<0,
\]
and
\[
J_v(u_1)\le J_v(u)\quad\text{for every }u\in H^1(\mathbb{R})\text{ with }\inf_{\mathbb{R}}u\in(\bar a,0).
\]
\end{theorem}

\begin{proof}
By Proposition~\ref{prop:propiedades hv}(b), the function $h_v$ is continuous on $[\bar a,0]$, so its minimum on this interval is attained at some $a^\flat\in[\bar a,0]$, and, by Proposition~\ref{prop:propiedades hv}(c),
\[
h_v(a^\flat)=\min_{a\in[\bar a,0]}h_v(a)<0 .
\]
Bearing in mind that $h_v(0)=0$ and $h_v(\bar a)>h_v(a^\flat)$ by \eqref{eq:criterion}, we deduce that $a^\flat\in(\bar a,0)\subset(d_v,0)$. By Proposition~\ref{prop: h min}, there exists $u_1\in\mathcal I_{a^\flat}$ such that
\[
J_v(u_1)=h_v(a^\flat)\ \le\ h_v(a)=\inf_{\mathcal I_a}J_v,\qquad\text{for every }a\in(\bar a,0),
\]
that is, $J_v(u_1)\le J_v(u)$ for every $u\in H^1(\mathbb{R})$ with $u\le0$ and $\inf_{\mathbb{R}}u\in(\bar a,0)$. Now let $u$ belong to
\[
\mathcal O_{\bar a}:=\Big\{u\in H^1(\mathbb{R}):\ \inf_{\mathbb{R}}u\in(\bar a,0)\Big\},
\]
which is open in $H^1(\mathbb{R})$, since $\big|\inf_{\mathbb{R}}u-\inf_{\mathbb{R}}w\big|\le\|u-w\|_{L^\infty(\mathbb{R})}\le\frac1{\sqrt2}\|u-w\|_{H^1(\mathbb{R})}$ for every $u,w\in H^1(\mathbb{R})$. Then $u^-=\min\{u,0\}$ satisfies $u^-\le0$ and $\inf_{\mathbb{R}}u^-=\inf_{\mathbb{R}}u\in(\bar a,0)$, so that, by Proposition~\ref{prop:negative_part},
\[
J_v(u_1)\le J_v(u^-)\le J_v(u).
\]
Since $u_1\in\mathcal O_{\bar a}$, it follows that $u_1$ is a local minimum of $J_v$ and, in particular, a solution to \eqref{eq:mainequation}.
\end{proof}

 Hypothesis \eqref{hyp:H2} is precisely \eqref{eq:criterion} with $\bar a=d_v$. Thus, the following result is an immediate consequence of Theorem~\ref{prop:criterion}.

\begin{corollary}
\label{Th_minimo}
If \eqref{hyp:H2} holds, then the functional $J_v$ has a local minimum $u_1$.
Moreover,
\[
J_v(u_1)=\min_{a\in[d_v,0]}h_v(a)<0
\qquad\text{and}\qquad
{d_v}<\inf_{x\in\mathbb{R}}u_1(x)=:a^{\#}<0 .
\]
\end{corollary}

We now turn to hypothesis \eqref{hyp:H1}. The existence of a local minimum
under \eqref{hyp:H1} is essentially due to Mari\c{s} \cite[Theorem~4.1]{Maris}, and here it follows at once from Theorem~\ref{prop:criterion}. Our contribution in Theorem~\ref{thm:H1} is the observation that the set
$V_1(\mu)$ of velocities at which \eqref{hyp:H1} holds is an interval with left endpoint $0$.

\begin{proof}[Proof of Theorem~\ref{thm:H1}]
Let $v\in V_1(\mu)$ and $v'\in(0,v]$. By \eqref{hyp:H1}, there exists $\bar a\in[d_v,0)$ such that $h_v(\bar a)\ge0$. Since $d_{v'}\le d_v$, we have $\bar a\in[d_{v'},0)$, and Proposition~\ref{prop:propiedades hv}(d) yields $h_{v'}(\bar a)\ge h_v(\bar a)\ge0$. Hence $v'\in V_1(\mu)$, and thus $(0,v]\subset V_1(\mu)$ for every $v\in V_1(\mu)$. In other words, $V_1(\mu)$ is an interval with left endpoint $0$, and $v_1(\mu)>0$ because $V_1(\mu)\neq\emptyset$.

Let us now fix $v\in V_1(\mu)$ and $\bar a$ as above, and let us show that $J_v$ has a local minimum.
By Proposition~\ref{prop:propiedades hv}(c), we have $\min_{a\in[\bar a,0]}h_v(a)<0\le h_v(\bar a)$, so that
 \eqref{eq:criterion} holds, and Theorem~\ref{prop:criterion} provides a local minimum of $J_v$, which is,
 in particular, a solution to \eqref{eq:mainequation}.

Finally, we have just proved that \eqref{eq:mainequation} has a solution for every $v\in V_1(\mu)$. Therefore, Corollary~\ref{thm:nonexist} implies that $V_1(\mu)\subset(0,\bar v]$, and thus $v_1(\mu)\le\bar v<\sqrt2$.
\end{proof}

\subsection{A sufficient condition, and the set of admissible velocities.}\label{subsec:sufficient}

Both hypotheses \eqref{hyp:H1} and \eqref{hyp:H2} hold whenever $h_v(d_v)\ge0$: \eqref{hyp:H1} with $a=d_v$, and \eqref{hyp:H2} because $\min_{a\in[d_v,0]}h_v(a)<0$
by Proposition~\ref{prop:propiedades hv}(c).
By Proposition~\ref{prop:propiedades hv}\,(b), this sufficient condition $h_v(d_v)\ge0$ is an explicit
smallness condition on the mass of $\mu$:
\begin{equation}\label{eq:Lambda0}
h_v({d_v})\geq0
\iff
\|\mu\|\ \leq\ \varphi_1(v)=\frac{2S_v}{2-v^{2}}
=\frac{8F_{v}({d_v})}{(2-v^{2})} .
\end{equation}
Of course,  \eqref{hyp:H1} and \eqref{hyp:H2} may hold for larger measures as well.

\begin{lemma}\label{lem:Lambda0}
The function $\varphi_1$ admits the representation
\begin{equation*}\label{eq:Lambda0rep}
\varphi_1(v)=2(2-v^{2})^{3/2}\int_0^1\frac{t^{2}(1-t^{2})}{2-(2-v^{2})(1-t^{2})}\,dt,
\end{equation*}
 is continuous and strictly decreasing on $[0,\sqrt2)$, where $\varphi_1(0):=\varphi_1(0^+)=\frac{4\sqrt2}{3}$, and $\varphi_1(\sqrt2^-)=0$.
\end{lemma}

\begin{proof}
Writing $r=1+s$ in \eqref{eq:defF} we have
\[
F_{v}({d_v})=\int_{v/\sqrt2}^{1}\frac{(1-r^{2})\sqrt{2r^{2}-v^{2}}}{2r}\,dr ,
\]
and the substitution $2r^{2}=v^{2}+(2-v^{2})t^{2}$, $t\in[0,1]$  and the identity $v^{2}+(2-v^{2})t^{2}=2-(2-v^{2})(1-t^{2})$
 give
\[
\begin{aligned}
F_{v}(d_v)
&=\frac{(2-v^{2})^{5/2}}{4}\int_0^1\frac{t^{2}(1-t^{2})}{2-(2-v^{2})(1-t^{2})}\,dt .
\end{aligned}
\]
 This together with
the definition of $\varphi_1$ given in \eqref{eq:Lambda0} yields the representation of $\varphi_1$. Clearly, this representation shows that $\varphi_1$  is continuous.

As $v$ increases, the factor $(2-v^{2})^{3/2}$ strictly decreases, while for every
$t\in(0,1)$ the denominator $2-(2-v^{2})(1-t^{2})$ is positive and strictly increases; hence
$\varphi_1$ is strictly decreasing in $v$.
The two limits follow  immediately.
\end{proof}

A consequence of Lemma~\ref{lem:Lambda0} is that the set of velocities for which \eqref{eq:Lambda0} holds is an
interval. Combining it with Theorem~\ref{thm:H1} and Corollary~\ref{Th_minimo} we obtain the following: for a fixed impurity, a stationary solution
exists for every {velocity} below a critical one. This is in
agreement with the superfluidity criterion.

\begin{corollary}\label{cor:interval}
 Assume that
$\|\mu\|<\frac{4\sqrt2}{3}$, and set
\[
v_*(\mu):=\varphi_1^{-1}\big(\|\mu\|\big)\in(0,\sqrt2).
\]
Then $\big(0,v_*(\mu)\big]\subset V_1(\mu)\cap V_2(\mu)$ and  problem \eqref{eq:mainequation} has a solution for every $v\in(0,v_*(\mu)]$.
 In
particular, for every $v\in(0,\sqrt2)$
\eqref{eq:mainequation} has a solution whenever $0<\|\mu\|<\varphi_1(v)$ (which recovers part~\ref{item:Maris_thm_localmin} of Mari\c{s}' result).
\end{corollary}

\section{Existence of a second solution}
\label{sec:mountainpass}

Throughout this section we assume \eqref{hyp:H2},  we use the notation
\[
m_v:=\min_{a\in[d_v,0]}h_v(a),
\]
and we denote by $u_1$ the local
minimum given by  Corollary~\ref{Th_minimo}, so that $J_v( u_1 )=m_v<0$ and
$\inf_{\mathbb{R}} u_1=a^{\#}\in({d_v},0)$.

Endowing $X$ with the $H^1(\mathbb{R})$ topology, we consider the class of paths
\begin{equation}\label{mountain pass points}
\Gamma:=\left\{\gamma\in C\big([0,1];X\big):\ \gamma(0)= u_1,\
\inf_{\mathbb{R}}\gamma(1)<{d_v},\ J_v(\gamma(1))<m_v\right\},
\end{equation}
and the mountain pass level
\begin{equation}\label{eq:cv}
c(v):=\inf_{\gamma\in\Gamma}\ \max_{t\in[0,1]}J_v(\gamma(t)).
\end{equation}
 It  will be proved in
Proposition~\ref{prop:path} that $\Gamma \not= \emptyset$. Let us assume for the moment that this is true and see that $J_v$ verifies the mountain pass geometry. Indeed,
since $H^1(\mathbb{R})\hookrightarrow L^{\infty}(\mathbb{R})$ and
$\big|\inf_{\mathbb{R}}u-\inf_{\mathbb{R}}w\big|\le\|u-w\|_{L^{\infty}(\mathbb{R})}$, for
every $\gamma\in\Gamma$ the function $t\mapsto\inf_{\mathbb{R}}\gamma(t)$ is continuous on
$[0,1]$, with value $a^{\#}$ at $t=0$ and value smaller than ${d_v}$ at $t=1$. By the
intermediate value theorem there exists $t_0\in(0,1)$ with
$\inf_{\mathbb{R}}\gamma(t_0)={d_v}$, so that
\[
\max_{t\in[0,1]}J_v(\gamma(t))\ \ge\ J_v(\gamma(t_0))\ \ge\ h_v({d_v}).
\]
Therefore, by \eqref{hyp:H2}, we deduce the finiteness of $c(v)$ and the mountain pass geometry
\begin{equation}\label{eq:mountain_pass_level}
c(v)\ \ge\ h_v({d_v})\ >\ m_v\ =\ J_v( u_1)\ >\ J_v(\gamma(1))
\qquad\text{for every }\gamma\in\Gamma .
\end{equation}

 We shall see in Section~\ref{subsec:PS} that every Palais--Smale sequence at any level below $m_v+S_v$, where $S_v$ is the free action of the dark soliton defined in \eqref{eq:Sv}, has a subsequence converging strongly in $H^1(\mathbb{R})$. We next prove that $c(v)<m_v+S_v$, so that this applies to the mountain pass level. To this end, we construct an admissible path along which the action stays below $m_v+S_v$; in particular, this shows that $\Gamma\neq\emptyset$. The idea is the following. Let $t\in[d_v,a^{\#})$ and consider the mirrored tail $u_t$,
a well of depth $t$ whose free action is $J_v^\infty(u_t)=4F_v(t)$ by
\eqref{eq:Eua}. If this well is placed far away from the impurity, then it does
not interact with $u_1$, and
\[
J_v\big(u_1+u_t(\cdot-y)\big)\ \longrightarrow\ J_v(u_1)+J_v^\infty(u_t)
=m_v+4F_v(t)\qquad\text{as }|y|\to\infty
\]
(see Lemma~\ref{lem:split}); notice that, for $|y|$ large, $u_1+u_t(\cdot-y)$ is close in $H^1(\mathbb{R})$ to $\min\{u_1,u_t(\cdot-y)\}$, since the two wells are far apart. If, instead, the well is dug into $u_1$ at a point
$p$ where $u_1$ attains its infimum $a^{\#}$, then Lemma~\ref{lem:dig} gives
\[
J_v\big(\min\{u_1,u_t(\cdot-p)\}\big)\ \le\ m_v+4F_v(t)-4F_v(a^{\#}),
\]
because the new well replaces the one already present in $u_1$, whose free
action is at least $4F_v(a^{\#})$. For $t=d_v$ the mirrored tail is the dark soliton
and $4F_v(d_v)=S_v$. Hence, the first configuration has action close to $m_v+S_v$,
whereas the second one
stays below it by the gain $4F_v(a^{\#})>0$. Such configurations, however,
cannot be the end-point of an admissible path, since every $u\in X$ with
$\inf_{\mathbb{R}}u\ge d_v$ satisfies $J_v(u)\ge m_v$. The path must therefore
be continued below the level $d_v$, where $W_v$ is negative, so that widening
the bottom of the well makes the action as negative as we wish. Making this
precise, we obtain the following upper bound.

\begin{proposition}\label{prop:path}
Assume \eqref{hyp:H2}. Then $\Gamma\neq\emptyset$ and
\begin{equation*}\label{eq:pathbound}
c(v)\ <\ m_v+S_v .
\end{equation*}
\end{proposition}
\begin{proof}
Let $p$ be a point where $u_1$ attains its infimum $a^{\#}$, and put
$K:=m_v+S_v-4F_{v}(a^{\#})$.  Fix $\varepsilon>0$. We shall construct
$\gamma\in\Gamma$ with
\begin{equation}\label{eq:pathbound-eps}
\max_{t\in[0,1]}J_v(\gamma(t))\ \le\ K+\varepsilon .
\end{equation}
Since $\Gamma$ does not depend on $\varepsilon$, this gives $c(v)\le K$. Since $a^{\#}<0$, we have $F_{v}(a^{\#})>0$, and hence $K<m_v+S_v$ concluding the proof.

We first fix the parameters. Since $W_{v}({d_v})=0$ and $W_{v}$ is continuous, we may choose
\[
b\in\Big({d_v},\ \min\big\{-1+v\sqrt{2},\ a^{\#},\ \beta\big\}\Big)
\]
with
\begin{equation}\label{eq:bchoice}
2W_{v}(b)\le\frac{\varepsilon}{2}
\qquad\text{and}\qquad
b-{d_v}<\frac{\sqrt\varepsilon}{2},
\end{equation}
and then $s_1$ with
\begin{equation}\label{eq:schoice}
b-{d_v}<s_1<\min\Big\{\frac{v}{\sqrt{2}},\ \frac{\sqrt\varepsilon}{2}\Big\},
\end{equation}
which is possible because the inequality $b<-1+v\sqrt{2}$ gives $b-{d_v}<\frac{v}{\sqrt2}$, and
\eqref{eq:bchoice} gives $b-{d_v}<\frac{\sqrt\varepsilon}{2}$. Thus $a_1:=b-s_1$ satisfies
$-1<a_1<{d_v}$, since $1+{d_v}=\frac{v}{\sqrt2}$. Every piece of the following path is of the
form $\min\{u_1,\rho\}$ for a function $\rho$ satisfying the hypotheses of
Lemma~\ref{lem:dig} with $w=u_1$ and $a'=a^{\#}$, so that this lemma gives
\[
J_v\big(\min\{u_1,\rho\}\big)\ \le\ m_v+J_v^\infty(\rho)-4F_{v}(a^{\#}),
\]
and the only thing to be computed along the way is the free action $J_v^\infty(\rho)$ of
each $\rho$. The path consists of four pieces.

\emph{Piece 1: digging down to the level $b$.} For $t\in[b,0]$ let
$z_t:=\min\big\{u_1,u_t(\cdot-p)\big\}$. The map $t\mapsto u_t$ is continuous into
$H^1(\mathbb{R})$, and hence so is $t\mapsto z_t$; also $z_0=\min\{u_1,0\}=u_1$. For
$t\in[a^{\#},0]$, Lemma~\ref{lem:shallow} gives $J_v(z_t)\le J_v(u_1)=m_v\le K$. For
$t\in[b,a^{\#})$, the function $\rho=u_t(\cdot-p)$ satisfies hypotheses (a)--(b) of Lemma~\ref{lem:dig} with $\lambda=0$, so
\eqref{eq:digua} gives
\[
J_v(z_t)\ \le\ m_v+4F_{v}(t)-4F_{v}(a^{\#})\ \le\ m_v+S_v-4F_{v}(a^{\#})=K .
\]
We traverse $t$ from $0$ down to $b$; the end-point is $z_b$, with
$\inf_{\mathbb{R}}z_b=b$.

\emph{Piece 2: opening a plateau at the level $b$.} For $\lambda\in[0,1]$ let $P_\lambda$ be
the function equal to $b$ on $[p-\lambda,p+\lambda]$, to $u_b(x-p+\lambda)$ for
$x<p-\lambda$ and to $u_b(x-p-\lambda)$ for $x>p+\lambda$. Then
$P_0=u_b(\cdot-p)$, each $P_\lambda$ satisfies hypotheses (a)--(b) of Lemma~\ref{lem:dig} with that $\lambda$, and by
\eqref{eq:Eua}
\begin{equation}\label{eq:EP}
J_v^\infty(P_\lambda)=4F_{v}(b)+2\lambda\,W_{v}(b)\qquad(0\le\lambda\le1).
\end{equation}
The map $\lambda\mapsto P_\lambda$ is clearly continuous
into $H^1(\mathbb{R})$. Hence
$y_\lambda:=\min\{u_1,P_\lambda\}$ is continuous in $\lambda$, $y_0=z_b$,
$\inf_{\mathbb{R}}y_\lambda=b$, and by Lemma~\ref{lem:dig}, \eqref{eq:EP},
$4F_{v}(b)\le S_v$ and \eqref{eq:bchoice},
\[
J_v(y_\lambda)\ \le\ m_v+4F_{v}(b)+2\lambda W_{v}(b)-4F_{v}(a^{\#})\ \le\ K+2W_{v}(b)\ \le\ K+\frac\varepsilon2 .
\]
We traverse $\lambda$ from $0$ to $1$ and set $P:=P_1$.

\emph{Piece 3: crossing the level ${d_v}$.} Let $\theta(x):=(1-|x-p|)_+$ be the tent function
on $[p-1,p+1]$, so that $\theta(p)=1$ and $\int_{\mathbb{R}}|\theta'|^2=2$. For
$s\in[0,s_1]$ put $Q_s:=P-s\theta$ and $\xi_s:=\min\{u_1,Q_s\}$, which is continuous in $s$
with $\xi_0=y_1$. The function $Q_s$ satisfies hypotheses (a)--(b) of Lemma~\ref{lem:dig} with $\lambda=1$, since
$Q_s\le b<a^{\#}$ on $[p-1,p+1]$ and $Q_s=P$ outside, and
$\inf_{\mathbb{R}}Q_s=Q_s(p)=b-s>-1$. As $Q_s$ and $P$ differ only on $[p-1,p+1]$, where
$P\equiv b$, and as $b-s\theta\in[b-s,b]\subset(-1,\beta]$, where $W_{v}$ is increasing by
Lemma~\ref{lem:Wprops}(b), \eqref{eq:EP} with $\lambda=1$ gives
\begin{equation}\label{eq:EQ}
J_v^\infty(Q_s)=4F_{v}(b)+\int_{p-1}^{p+1}\Big(s^2|\theta'|^2+W_{v}(b-s\theta)\Big)dx
\ \le\ 4F_{v}(b)+2s^2+2W_{v}(b).
\end{equation}
Hence, by Lemma~\ref{lem:dig}, \eqref{eq:bchoice} and \eqref{eq:schoice},
\[
J_v(\xi_s)\ \le\ K+2s_1^2+2W_{v}(b)\ \le\ K+\varepsilon\qquad(0\le s\le s_1),
\]
while $\inf_{\mathbb{R}}\xi_s=b-s$, which at $s=s_1$ equals $a_1<{d_v}$. Set $Q:=Q_{s_1}$;
note that $Q$ is nondecreasing in $|x-p|$ with $Q(p)=a_1$.

\emph{Piece 4: widening the bottom below ${d_v}$.} For $\ell\ge0$ let $Q^\ell(x):=a_1$ for
$|x-p|\le\ell$ and $Q^\ell(x):=Q\big(p+\operatorname{sgn}(x-p)(|x-p|-\ell)\big)$ for
$|x-p|>\ell$, and put $\omega_\ell:=\min\{u_1,Q^\ell\}$. Then $Q^0=Q$, the map
$\ell\mapsto Q^\ell$ is continuous into $H^1(\mathbb{R})$ as in Piece 2, $Q^\ell$ satisfies
hypotheses (a)--(b) of Lemma~\ref{lem:dig} with $\lambda=1+\ell$, $\inf_{\mathbb{R}}Q^\ell=a_1$, and
$J_v^\infty(Q^\ell)=J_v^\infty(Q)+2\ell\,W_{v}(a_1)$. Hence, by Lemma~\ref{lem:dig} and \eqref{eq:EQ} with
$s=s_1$,
\[
J_v(\omega_\ell)\ \le\ K+\varepsilon+2\ell\,W_{v}(a_1)\qquad(\ell\ge0).
\]
Since $a_1\in(-1,{d_v})$ we have $W_{v}(a_1)<0$, so the right-hand side tends to $-\infty$ as
$\ell\to\infty$. Choose $\ell_0$ with $K+\varepsilon+2\ell_0W_{v}(a_1)<m_v$ and set
$\hat{u}:=\omega_{\ell_0}$;  then $\inf_{\mathbb{R}}\hat{u}=a_1<{d_v}$ and $J_v(\hat{u})<m_v$.

Concatenating the four pieces, which match at their end-points ($z_b=y_0$, $y_1=\xi_0$,
$\xi_{s_1}=\omega_0$) and reparametrizing on $[0,1]$, we obtain a continuous
$\gamma:[0,1]\to X$ with $\gamma(0)=u_1$ and $\gamma(1)=\hat{u}$. Since
$\inf_{\mathbb{R}}\hat{u}<{d_v}$ and $J_v(\hat{u})<m_v$, we have $\gamma\in\Gamma$, and
\eqref{eq:pathbound-eps} holds.
\end{proof}

\begin{remark}\label{rem:Maris_path}
The path constructed in the proof of Proposition~\ref{prop:path} is inspired by
those of \cite[Lemmas~5.4--5.6]{Maris}, from which we borrow two devices: the
family $t\mapsto\min\big\{u_1,u_t(\cdot-p)\big\}$ of Piece~1, which digs a well
into a given function, and the insertion of a plateau at the bottom of a
function, used in Pieces~2 and~4. The purpose, however, is different. In
\cite{Maris} these devices are applied to an arbitrary function whose infimum
is close to $d_v$, in order to deform it, without increasing the action, into
a fixed function with infimum $d_v$. This yields the separation property
required by the mountain pass theorem of Ghoussoub and Preiss
\cite{GhoussoubPreiss}, and the two solutions are then distinguished by their
depth. No upper bound on the mountain pass level is needed, but the
deformation requires $\mu$ to be compactly supported and uses convexity
properties of $W_v$. Here, instead, the well is dug into the local minimum
$u_1$ itself, which produces the gain $4F_v(a^{\#})$ in the proof of Proposition~\ref{prop:path}
and hence an upper bound on $c(v)$, and the path ends below the level $d_v$.
The two solutions are then distinguished by their action.
\end{remark}

As a consequence of Proposition~\ref{prop:path}, and since the level $m_v$ is
a lower bound for the action of every critical point of $J_v$, the mountain
pass level lies below the threshold at which a dark soliton may escape to
infinity.

\begin{proposition}\label{prop:estimate for critical points}
 If  \eqref{hyp:H2} holds true, then every critical point $w\in X$ of $J_v$ satisfies
\[
c(v)\ <\ J_v(w)+S_v.
\]
\end{proposition}

\begin{proof}
By Theorem~\ref{thm:lowerbound} we have $\inf_{\mathbb{R}}w\in[{d_v},0]$, so by the definition
\eqref{eq:definition h} of $h_v$ and of $m_v$,
\[
J_v(w)\ \ge\ h_v\big(\inf_{\mathbb{R}}w\big)\ \ge\ m_v .
\]
Combining with Proposition~\ref{prop:path},
\[
c(v)\ <\ m_v+S_v\ \le\ J_v(w)+S_v. \qedhere
\]
\end{proof}
\subsection{Palais--Smale condition.}\label{subsec:PS}
In this subsection we prove that $J_v$ satisfies the
Palais--Smale condition at the mountain pass level $c(v)$. The difficulty is
that a bounded Palais--Smale sequence need not converge strongly: part of it
may escape to infinity, where the impurity is not felt and the action reduces
to the unperturbed functional $J_v^\infty$, which is invariant under
translations. We first describe how compactness may be lost. This is done in
three lemmas, which lead to a concentration--compactness alternative for
bounded Palais--Smale sequences at an arbitrary level
(Proposition~\ref{prop:alternative}). We then show in
Theorem~\ref{thm:strong} that the Palais--Smale sequences at the level $c(v)$
are bounded and stay away from the singular value $-1$, and that for them only
strong convergence is possible.

The first lemma is the counterpart of the splitting results of Brezis--Lieb type \cite{BrezisLieb} in \cite[Lemmas~4.10 and~4.11]{DeLaireLopezMartinez}. It shows that, along a sequence converging weakly to a critical
point $w$, both the action and its derivative split: the remainder $w_n-w$ only
sees the unperturbed functional $J_v^\infty$.
\begin{lemma}\label{lem:split}
Let  $\Lambda>0$, $\delta\in(0,1)$ and $(w_n)\subset X$ be such that
$\lVert w_{n}\rVert_{H^{1}}\le\Lambda$ and $w_{n}\ge-1+\delta$ for every $n\in\mathbb{N}$.
If $w_{n}$ converges weakly in $H^{1}(\mathbb{R})$ to a critical point $w$ of $J_v$, then
$\varrho_{n}:=w_{n}-w$ satisfies
\begin{itemize}
\item[{\rm (a)}] $\varrho_{n}\ge-1+\delta$,
\item[{\rm (b)}] $\lVert\varrho_{n}\rVert_{H^{1}}\le2\Lambda$, and
\item[{\rm(c)}] $\displaystyle
\lim_{n\to\infty}\Bigl|J_v(w_n)-J_v(w)-J_v^\infty(\varrho_{n})\Bigr|
=\lim_{n\to\infty}\bigl\lVert(J_v^\infty)'(\varrho_{n})-J_v'(w_n)\bigr\rVert_{H^{-1}(\mathbb{R})}=0 .$
\end{itemize}
The same holds for $\mu=0$, that is, if $w$ is a critical point
of $J_v^\infty$ and $J_v$ is replaced by $J_v^\infty$ in (c).
\end{lemma}

\begin{proof}
(a) By Theorem~\ref{thm:lowerbound}, $w\le0$, so $\varrho_n=w_n-w\ge w_n\ge-1+\delta$. Moreover, $w\ge-1+\delta$, since $w_n\to w$ pointwise.

(b) By weak lower semicontinuity of the norm, $\|w\|_{H^1}\le\Lambda$, so $\|\varrho_n\|_{H^1}\le\|w_n\|_{H^1}+\|w\|_{H^1}\le2\Lambda$.

(c) Since $\varrho_n\rightharpoonup0$ in $H^1(\mathbb{R})$, Lemma~\ref{lem:cross} gives
\begin{equation}\label{eq:split-cross}
\int_{\mathbb{R}}|w|\,|\varrho_n|\,dx\to0,\qquad\int_{\mathbb{R}}|\varrho_n|\,d\mu\to0 .
\end{equation}
Expanding $J_v(w_n)$ with $w_n=w+\varrho_n$, we obtain
\begin{align*}
J_v(w_n)&-J_v(w)-J_v^\infty(\varrho_n)=2\int_{\mathbb{R}}w'\varrho_n'\,dx\\
&+\int_{\mathbb{R}}\big[W_{v}(w+\varrho_n)-W_{v}(w)-W_{v}(\varrho_n)\big]dx+\int_{\mathbb{R}}\varrho_n(w_n+w+2)\,d\mu .
\end{align*}
The first term tends to zero by weak convergence, and so does the last one by \eqref{eq:split-cross}, since $w_n+w+2$ is bounded. To estimate the second term, note that, for $s,t\in[0,1]$, the point $sw+t\varrho_n$ lies in $[-1+\delta,\sqrt2\Lambda]$: if $\varrho_n\ge0$, then $sw+t\varrho_n\ge w\ge-1+\delta$, while if $\varrho_n<0$, then $sw+t\varrho_n\ge w+\varrho_n=w_n\ge-1+\delta$; and $sw+t\varrho_n\le|\varrho_n|\le\|\varrho_n\|_{L^\infty}\le\frac1{\sqrt2}\|\varrho_n\|_{H^1}\le\sqrt2\Lambda$ by (b) and the embedding $H^1(\mathbb{R})\hookrightarrow L^\infty(\mathbb{R})$. Since $W_{v}(0)=0$,
\[
W_{v}(w+\varrho_n)-W_{v}(w)-W_{v}(\varrho_n)=w\,\varrho_n\int_0^1\!\!\int_0^1W_{v}''(sw+t\varrho_n)\,ds\,dt ,
\]
so that $|W_{v}(w+\varrho_n)-W_{v}(w)-W_{v}(\varrho_n)|\le C|w|\,|\varrho_n|$, with $C:=\max_{[-1+\delta,\sqrt2\Lambda]}|W_{v}''|$, and the second term also tends to zero by \eqref{eq:split-cross}.

Similarly, since $J_v'(w)=0$, for every $\varphi\in H^1(\mathbb{R})$ we have
\[
\big\langle(J_v^\infty)'(\varrho_n)-J_v'(w_n),\varphi\big\rangle=\int_{\mathbb{R}}\big[W_{v}'(\varrho_n)-W_{v}'(w_n)+W_{v}'(w)\big]\varphi\,dx-2\int_{\mathbb{R}}\varrho_n\varphi\,d\mu ,
\]
and the same argument, with $W_{v}'$ in place of $W_{v}$ and $W_{v}'(0)=0$, gives $|W_{v}'(w+\varrho_n)-W_{v}'(w)-W_{v}'(\varrho_n)|\le A|w|\,|\varrho_n|$, with $A:=\max_{[-1+\delta,\sqrt2\Lambda]}|W_{v}'''|$. Since $\|\varphi\|_{L^\infty}\le\frac1{\sqrt2}\|\varphi\|_{H^1}$, we conclude
\[
\big\|(J_v^\infty)'(\varrho_n)-J_v'(w_n)\big\|_{H^{-1}(\mathbb{R})}\le\frac1{\sqrt2}\Big[A\int_{\mathbb{R}}|w|\,|\varrho_n|\,dx+2\int_{\mathbb{R}}|\varrho_n|\,d\mu\Big]\to0 .
\]

 For $\mu=0$ the same proof applies, since $w\le0$ also in this case, by Lemma~\ref{lem:classification}.
\end{proof}

 The second lemma rules out vanishing: an almost critical sequence for $J_v^\infty$
 whose mass does not concentrate around
any sequence of points converges strongly to zero. It is essentially a consequence of a well-known lemma of Lions \cite[Lemma~I.1]{Lions84}.

\begin{lemma}\label{lem:vanish}
Let $\delta\in(0,1)$ and $(z_n)\subset X$ be such that $z_{n}\ge-1+\delta$ for every
$n\in\mathbb{N}$, $(z_n)$ is bounded in $H^1(\mathbb{R})$ and
$\lVert(J_v^\infty)'(z_n)\rVert_{H^{-1}(\mathbb{R})}\to0$. If
\[
\sup_{y\in\mathbb{R}}\int_{y-1}^{y+1}z_{n}^{2}\,dx\ \longrightarrow\ 0 ,
\]
then $z_{n}\to0$ in $H^{1}(\mathbb{R})$.
\end{lemma}

\begin{proof}
Let $\Lambda:=\sup_n\|z_n\|_{H^1}$. Since $(z_n)$ is bounded in $H^1(\mathbb{R})$, the assumption of the lemma and \cite[Lemma~I.1]{Lions84} imply that $z_n\to0$ in $L^3(\mathbb{R})$.
Write $W_{v}'(s)=s\,\Theta(s)$, with $\Theta(s):=\int_0^1W_{v}''(ts)\,dt$, which is continuous on $(-1,\infty)$ and satisfies $\Theta(0)=W_{v}''(0)=2(2-v^2)$. Choose $r>0$ such that $\Theta\ge2-v^2$ on $[-r,r]$, and let $M:=\max\{|\Theta(s)|:\ -1+\delta\le s\le\Lambda/\sqrt2\}$, which bounds $|\Theta(z_n)|$, since $\|z_n\|_{L^\infty}\le\frac1{\sqrt2}\|z_n\|_{H^1}\le\Lambda/\sqrt2$. Since $z_n^2\le|z_n|^3/r$ on $\{|z_n|\ge r\}$,
\begin{align*}
\big\langle(J_v^\infty)'(z_n),z_n\big\rangle&=2\int_{\mathbb{R}}(z_n')^2dx+\int_{\mathbb{R}}\Theta(z_n)z_n^2dx\\
&\ge2\int_{\mathbb{R}}(z_n')^2dx+(2-v^2)\int_{\mathbb{R}}z_n^2dx\\
&\qquad-\big(M+2-v^2\big)\int_{\{|z_n|\ge r\}}z_n^2dx\\
&\ge(2-v^2)\|z_n\|_{H^1}^2-\frac{M+2-v^2}{r}\|z_n\|_{L^3(\mathbb{R})}^3 .
\end{align*}
The left-hand side is bounded by $\Lambda\|(J_v^\infty)'(z_n)\|_{H^{-1}}\to0$, and the last term tends to zero, so $z_n\to0$ in $H^1(\mathbb{R})$.
\end{proof}

 The third lemma describes the almost critical sequences for $J_v^\infty$ that tend
weakly to zero: either they converge strongly, or they contain a dark soliton
escaping to infinity, and then their free action is a positive multiple of $S_v$.

\begin{lemma}\label{lem:least}
Let $\delta\in(0,1)$ and $(z_n)\subset X$ be such that
$z_{n}\ge-1+\delta$ for every $n\in\mathbb{N}$, $z_{n}\rightharpoonup0$ in $H^{1}(\R)$ and
$\lVert(J_v^\infty)'(z_n)\rVert_{H^{-1}(\mathbb{R})}\to0$, and let
$k\in\mathbb{N}$ be such that
\[
(k-1)\lVert u_v^\infty\rVert_{H^{1}(\mathbb{R})}^{2}
\ \leq\ \limsup_{n}\lVert z_{n}\rVert_{H^{1}(\mathbb{R})}^{2}
\ <\ k\lVert u_v^\infty\rVert_{H^{1}(\mathbb{R})}^{2} .
\]
If $L:=\lim_{n\to\infty}J_v^\infty(z_n)$ exists, then
\begin{itemize}
\item[(a)] $L=0$ and $z_{n}\to0$ in $H^{1}(\R)$ if $k=1$,
\item[(b)] $L=(k-1)\,S_v$ if $k\geq 2$.
\end{itemize}
\end{lemma}

\begin{proof}
Throughout the proof, $U$ denotes a translate of $u_v^\infty$, so that $\|U\|_{H^1}=\|u_v^\infty\|_{H^1}$ and $J_v^\infty(U)=S_v$. Passing to a subsequence, we may assume that $\ell:=\lim_n\|z_n\|_{H^1}^2$ exists and equals the $\limsup$ in the statement; this does not change $k$ or $L$.

\emph{Step 1: extraction of a dark soliton.} We claim that, if $z_n\not\to0$ in $H^1(\mathbb{R})$, then there are a subsequence, points $y_n\in\mathbb{R}$ with $|y_n|\to\infty$ and a translate $U$ of $u_v^\infty$ such that $\varrho_n:=z_n(\cdot+y_n)-U$ satisfies the assumptions of the lemma, with
\begin{equation}\label{eq:least-extract}
\lim_{n\to\infty}\|\varrho_n\|_{H^1}^2=\ell-\|u_v^\infty\|_{H^1}^2,\qquad\lim_{n\to\infty}J_v^\infty(\varrho_n)=L-S_v.
\end{equation}
By Lemma~\ref{lem:vanish}, there are a subsequence, $\varepsilon_0>0$ and $y_n\in\mathbb{R}$ with $\int_{y_n-1}^{y_n+1}z_n^2\,dx\ge\varepsilon_0$. The translates $\tilde z_n:=z_n(\cdot+y_n)$ are bounded in $H^1(\mathbb{R})$, so, up to a subsequence, $\tilde z_n\rightharpoonup \omega$ in $H^1(\mathbb{R})$ and uniformly on $[-1,1]$; hence $\int_{-1}^1\omega^2\ge\varepsilon_0$, $\omega\ne0$, and $\omega\ge-1+\delta$. Since $z_n\rightharpoonup0$ and $\omega\ne0$, the sequence $(y_n)$ has no bounded subsequence, that is, $|y_n|\to\infty$. Since $J_v^\infty$ is invariant under translations, $\|(J_v^\infty)'(\tilde z_n)\|_{H^{-1}}\to0$, and passing to the limit in $\langle(J_v^\infty)'(\tilde z_n),\varphi\rangle$ for $\varphi\in C_c^\infty(\mathbb{R})$, by weak and locally uniform convergence, we get $(J_v^\infty)'(\omega)=0$. By Lemma~\ref{lem:classification}, $\omega=U$ for some translate $U$ of $u_v^\infty$. Lemma~\ref{lem:split}, applied with $\mu=0$, $w_n=\tilde z_n$ and $w=U$, shows that $\varrho_n\ge-1+\delta$, $\varrho_n\rightharpoonup0$, $\|(J_v^\infty)'(\varrho_n)\|_{H^{-1}}\to0$, and $J_v^\infty(\varrho_n)=J_v^\infty(z_n)-J_v^\infty(U)+o(1)$. Finally, $\|\tilde z_n\|_{H^1}^2=\|\varrho_n\|_{H^1}^2+\|U\|_{H^1}^2+2(\varrho_n,U)_{H^1}$, and the last term tends to zero, which gives \eqref{eq:least-extract}.

\emph{Step 2: proof of (a).} Let $k=1$, that is, $\ell<\|u_v^\infty\|_{H^1}^2$. If $z_n\not\to0$, Step 1 applied to a subsequence bounded away from zero would give $\lim_n\|\varrho_n\|_{H^1}^2=\ell-\|u_v^\infty\|_{H^1}^2<0$, which is absurd. Hence $z_n\to0$ in $H^1(\mathbb{R})$ and, by continuity of $J_v^\infty$, $L=J_v^\infty(0)=0$.

\emph{Step 3: proof of (b).} We argue by induction on $k\ge2$. Since $\ell\ge(k-1)\|u_v^\infty\|_{H^1}^2>0$, we have $z_n\not\to0$, and Step 1 provides $\varrho_n$ satisfying the assumptions of the lemma with $\lim_n\|\varrho_n\|_{H^1}^2\in\big[(k-2)\|u_v^\infty\|_{H^1}^2,(k-1)\|u_v^\infty\|_{H^1}^2\big)$. If $k=2$, Step 2 gives $L-S_v=0$; if $k\ge3$, the induction hypothesis gives $L-S_v=(k-2)S_v$. In both cases $L=(k-1)S_v$.
\end{proof}

Combining Lemmas~\ref{lem:split} and~\ref{lem:least} we obtain the concentration--compactness alternative announced in the
Introduction: a bounded Palais--Smale sequence for $J_v$ that stays away from the singular value $-1$ can only lose compactness
through the escape of dark solitons to infinity.

\begin{proposition}\label{prop:alternative}
Let $c\in\mathbb{R}$, $\delta\in(0,1)$ and let $(u_n)\subset X$ be a bounded sequence in $H^1(\mathbb{R})$ such that
$u_n\ge-1+\delta$ for every $n\in\mathbb{N}$,
\[
J_v(u_n)\to c,\qquad\lVert J_v'(u_n)\rVert_{H^{-1}(\mathbb{R})}\to0,
\]
and $u_n\rightharpoonup u_*$ in $H^1(\mathbb{R})$. Then $u_*\in X$ is a critical point of $J_v$ and, up to a subsequence,
one of the following alternatives holds:
\begin{itemize}
\item[(a)] $u_n\to u_*$ in $H^1(\mathbb{R})$ and $J_v(u_*)=c$;
\item[(b)] there exist an integer $k\ge1$ and points $y_n\in\mathbb{R}$ with $|y_n|\to\infty$ such that
$u_n(\cdot+y_n)\rightharpoonup u_v^\infty$ in $H^1(\mathbb{R})$ and
\[
c=J_v(u_*)+k\,S_v .
\]
\end{itemize}
\end{proposition}

\begin{proof}
Up to a subsequence, $u_n\rightharpoonup u_*$ in $H^1(\mathbb{R})$ and locally uniformly, so that $u_*\ge-1+\delta$ and $u_*\in X$. Passing to the limit in $\langle J_v'(u_n),\varphi\rangle$ for $\varphi\in C_c^\infty(\mathbb{R})$, by weak and locally uniform convergence and Lemma~\ref{lem:cross}(c), we get $\langle J_v'(u_*),\varphi\rangle=0$ for every $\varphi\in C_c^\infty(\mathbb{R})$, and hence $J_v'(u_*)=0$ by density. Let $\varrho_n:=u_n-u_*$. By Lemma~\ref{lem:split}, $\varrho_n\ge-1+\delta$, $\varrho_n\rightharpoonup0$,
\begin{gather*}
\lim_{n\to\infty}J_v^\infty(\varrho_n)=c-J_v(u_*),\\
\|(J_v^\infty)'(\varrho_n)\|_{H^{-1}}\le\|(J_v^\infty)'(\varrho_n)-J_v'(u_n)\|_{H^{-1}}+\|J_v'(u_n)\|_{H^{-1}}\to0 .
\end{gather*}
Passing to a subsequence, we may assume that $\|\varrho_n\|_{H^1}^2$ converges. Let $j\in\mathbb{N}$ be the integer given by
Lemma~\ref{lem:least} for the sequence $(\varrho_n)$. If $j=1$, then $\varrho_n\to0$ in $H^1(\mathbb{R})$, that is, $u_n\to u_*$, and
$c-J_v(u_*)=0$, which is (a). If $j\ge2$, then $c-J_v(u_*)=(j-1)S_v$ and $\varrho_n\not\to0$ in $H^1(\mathbb{R})$. By Step~1 in the
proof of Lemma~\ref{lem:least}, there are a subsequence, points $y_n\in\mathbb{R}$ with $|y_n|\to\infty$ and $x_0\in\mathbb{R}$ such
that $\varrho_n(\cdot+y_n)\rightharpoonup u_v^\infty(\cdot-x_0)$ in $H^1(\mathbb{R})$. Since $|y_n|\to\infty$, we also have
$u_*(\cdot+y_n)\rightharpoonup0$, and hence $u_n(\cdot+y_n)=u_*(\cdot+y_n)+\varrho_n(\cdot+y_n)\rightharpoonup u_v^\infty(\cdot-x_0)$.
Replacing $y_n$ by $y_n+x_0$, we obtain (b) with $k=j-1$.
\end{proof}

We can now prove that the Palais--Smale condition holds at the mountain pass level. The point is that, by
Proposition~\ref{prop:estimate for critical points}, the level $c(v)$ is too low for a dark soliton to escape.

\begin{theorem}\label{thm:strong}
Assume \eqref{hyp:H2}. If $(u_{n})\subset X$ satisfies
\begin{equation}\label{eq:PS}
J_v(u_{n})\to c(v),
\qquad
\lVert J_v'(u_{n})\rVert_{H^{-1}(\mathbb{R})}\to0,
\end{equation}
then there exists a subsequence, still denoted by $u_n$, such that
$\inf_{n}\inf_{\mathbb{R}}(1+u_{n})>0$ and $u_{n}\rightarrow u_{\ast}$ in
$H^{1}(\mathbb{R})$, where $u_{\ast}$ is a critical point of $J_v$ with
$J_v(u_{\ast})=c(v)$.
\end{theorem}

\begin{proof}
Let $\varepsilon_n:=\|J_v'(u_n)\|_{H^{-1}}\to0$ and let $C>0$ be such that $|J_v(u_n)|\le C$ for every $n$.

\emph{Step 1: the positive parts vanish.} Testing $J_v'(u_n)$ with $u_n^+:=\max\{u_n,0\}$ and using that $W_{v}'>0$ on $(0,\infty)$ and $(1+u_n)u_n^+\ge0$, we get
\[
2\int_{\mathbb{R}}|(u_n^+)'|^2dx+\int_{\mathbb{R}}W_{v}'(u_n^+)\,u_n^+\,dx\le\varepsilon_n\|u_n^+\|_{H^1}.
\]
The function $s\mapsto W_{v}'(s)/s$ is continuous and positive on $(0,\infty)$, tends to $W_{v}''(0)=2(2-v^2)$ as $s\to0^+$ and to $+\infty$ as $s\to\infty$, so it is bounded from below by some $c_v>0$. Hence $\min\{2,c_v\}\|u_n^+\|_{H^1}^2\le\varepsilon_n\|u_n^+\|_{H^1}$, so that $u_n^+\to0$ in $H^1(\mathbb{R})$ and, by the embedding $H^1(\mathbb{R})\hookrightarrow L^\infty(\mathbb{R})$, $\sup_{\mathbb{R}}u_n\to0$.

\emph{Step 2: boundedness.} For $\lambda>0$, consider
\begin{align*}
(1+\lambda)J_v(u_n)-\tfrac\lambda2J_v'(u_n)u_n={}&\int_{\mathbb{R}}(u_n')^2dx+\int_{\mathbb{R}}\big(W_{v}(u_n)+\lambda R(u_n)\big)dx\\
&+\int_{\mathbb{R}}\big(u_n(u_n+2)+\lambda u_n\big)d\mu ,
\end{align*}
where  $R(s):=W_{v}(s)-\frac12W_{v}'(s)s$. The left-hand side is at most $(1+\lambda)C+\frac\lambda2\varepsilon_n\|u_n\|_{H^1}$, and the last integral is at least $-(1+\lambda)\|\mu\|$, since $u_n>-1$. A direct computation gives
\[
W_{v}(s)+\lambda R(s)=\frac{s^2(s+2)^2}{4(s+1)^2}\,H_\lambda(s),\qquad H_\lambda(s):=2(s+1)^2-v^2+\lambda\,q(s),
\]
where
\[
q(s):=-\frac{s}{s+2}\Big(2(s+1)^2+\frac{v^2}{s+1}\Big).
\]
The function $q$ is positive on $(-1,0)$, vanishes at $0$ and tends to $+\infty$ as $s\to-1^+$, and $|q(s)|\le C_1s$ on $[0,1]$ for some $C_1>0$. Let $k_0:=\frac{2-v^2}{4}$ and fix $\eta\in(0,1)$ with $2(1-\eta)^2-v^2\ge2k_0$. Choosing $\lambda$ large so that $\lambda\inf_{(-1,-\eta]}q\ge v^2+2k_0$, and then $\delta_1\in(0,1)$ with $\lambda C_1\delta_1\le k_0$, we obtain $H_\lambda\ge 2k_0$ on $(-1,\delta_1]$. By Step 1, $u_n\le\delta_1$ for $n$ large, and, since $\frac{(s+2)^2}{4(s+1)^2}\ge\frac14$ for $s>-1$,
\[
\int_{\mathbb{R}}(u_n')^2dx+k_0\,B(u_n)+\frac{k_0}{4}\int_{\mathbb{R}}u_n^2\,dx\le(1+\lambda)\big(C+\|\mu\|\big)+\tfrac\lambda2\,\varepsilon_n\|u_n\|_{H^1}
\]
for $n$ large, where $B$ is the functional in \eqref{eq:defB}. Hence $(u_n)$ and $(B(u_n))$ are bounded, and Lemma~\ref{lem: energia finita}(a) provides $\delta_0\in(0,1)$ with $u_n\ge-1+\delta_0$ for $n$ large.

\emph{Step 3: compactness.} Up to a subsequence, $u_n\rightharpoonup u_*$ in $H^1(\mathbb{R})$. By Step 2, the sequence $(u_n)$ satisfies the hypotheses of Proposition~\ref{prop:alternative} with $c=c(v)$ and $\delta=\delta_0$. Hence $u_*$ is a critical point of $J_v$ and, up to a subsequence, either $u_n\to u_*$ in $H^1(\mathbb{R})$ and $J_v(u_*)=c(v)$, or $c(v)=J_v(u_*)+k\,S_v\ge J_v(u_*)+S_v$ for some integer $k\ge1$. The second alternative contradicts Proposition~\ref{prop:estimate for critical points}, which completes the proof.
\end{proof}

\subsection{Proof of Theorem~\ref{thm:H2}.}
\label{subsec:secondsol}

In this subsection we prove the existence of a second solution, which is obtained as a critical point of $J_v$
at the mountain pass level $c(v)$. We first obtain a Palais--Smale sequence at this level.

To this end we use a mountain pass theorem in open sets due to Arcoya
and Sportelli \cite[Theorem~2.1]{ArcoyaSportelli}. That result is stated in
the framework of Szulkin's critical point theory \cite{Szulkin}, for
functionals of the form $\Psi+\mathcal F$, where $\Psi$ is convex, proper and
continuous on its closed domain and $\mathcal F$ is of class $C^1$ on an open
subset $\Lambda$ of a Banach space $E$; it assumes that the functional tends to
$+\infty$ along every sequence whose distance to $E\setminus\Lambda$ tends to
zero, and its proof is based on Ekeland's variational principle
\cite{Ekeland}. We only need the case $\Psi\equiv0$, in which the
variational inequality given by \cite{ArcoyaSportelli} becomes an estimate of
the norm of the derivative. However, $J_v$ tends to $-\infty$, and not to
$+\infty$, along bounded sequences approaching $\partial X$ (see Remark~\ref{rem:Jv-boundary}), so that the
blow-up assumption has to be modified. We state the result in the form we
need, for paths joining two given points, and using the letter $\mathcal P$ for the class of paths, to avoid
confusion with the class $\Gamma$ in \eqref{mountain pass points}.

\begin{theorem}\label{thm:AS}
Let $\Lambda$ be an open subset of a Banach space $E$,
$\mathcal I\in C^1(\Lambda;\R)$, $e_0,e_1\in\Lambda$, and
$\mathcal P_\Lambda:=\{\gamma\in C([0,1];\Lambda):\ \gamma(0)=e_0,\ \gamma(1)=e_1\}$.
Assume that
\[
c_1:=\max\{\mathcal I(e_0),\mathcal I(e_1)\}\ <\ c:=\inf_{\gamma\in\mathcal P_\Lambda}\max_{t\in [0,1]}\mathcal I(\gamma(t))\ <\ \infty,
\]
and that there exists $\ell<c$ such that, for every $R>0$,
\begin{equation}\label{eq:AS-boundary}
\rho_R:=\inf\Big\{\operatorname{dist}(u,E\setminus\Lambda):\ u\in\Lambda,\ \|u\|\le R,\ \ell\le\mathcal I(u)\le c+1\Big\}>0.
\end{equation}
Then, for every $\varepsilon\in(0,\min\{1,c-c_1,c-\ell\})$ and every
$\gamma\in\mathcal P_\Lambda$ with $\max_{[0,1]}\mathcal I\circ\gamma\le c+\frac\varepsilon2$,
there exists $q_\varepsilon\in\Lambda$ such that
\[
c-\varepsilon\le\mathcal I(q_\varepsilon)\le c+\frac\varepsilon2
\qquad\text{and}\qquad
\|\mathcal I'(q_\varepsilon)\|_{E^*}\le\sqrt\varepsilon .
\]
\end{theorem}

\begin{proof}
For $\Psi\equiv0$, $K=[0,1]$, $K_0=\{0,1\}$, $\gamma_0(0)=e_0$ and $\gamma_0(1)=e_1$, this is \cite[Theorem~2.1]{ArcoyaSportelli}, except
that there the blow-up of $\mathcal I$ at $\partial\Lambda$ is assumed instead
of \eqref{eq:AS-boundary}. The blow-up implies \eqref{eq:AS-boundary} for
every $\ell<c$.
Let us recall the scheme of the proof in \cite{ArcoyaSportelli}, in order to show that \eqref{eq:AS-boundary} suffices.

Fix $\varepsilon$ and $\gamma$ as in the statement, and let $R:=\max_{t\in[0,1]}\|\gamma(t)\|+1$. For $r>0$, consider the set
\[
\mathcal N_r:=\Big\{\eta\in C([0,1];E):\ \eta(0)=e_0,\ \eta(1)=e_1,\ \operatorname{dist}\big(\eta(t),E\setminus\Lambda\big)\ge r,\ \forall t\in[0,1]\Big\},
\]
which is a complete metric space with the distance $d(\eta_1,\eta_2):=\max_{t\in[0,1]}\|\eta_1(t)-\eta_2(t)\|$, and the functional $\Upsilon(\eta):=\max_{t\in[0,1]}\mathcal I(\eta(t))$, which is continuous on $\mathcal N_r$ and satisfies $\Upsilon\ge c$ there. For $r$ small enough, $\gamma\in\mathcal N_r$, and, since $\Upsilon(\gamma)\le c+\frac\varepsilon2\le\inf_{\mathcal N_r}\Upsilon+\frac\varepsilon2$, Ekeland's variational principle \cite{Ekeland} provides $\bar\gamma\in\mathcal N_r$ such that $\Upsilon(\bar\gamma)\le\Upsilon(\gamma)$, $d(\bar\gamma,\gamma)\le\sqrt\varepsilon$ and
\begin{equation}\label{eq:AS-ekeland}
\Upsilon(\eta)>\Upsilon(\bar\gamma)-\sqrt\varepsilon\,d(\eta,\bar\gamma)\qquad\text{for every }\eta\in\mathcal N_r\setminus\{\bar\gamma\}.
\end{equation}
The point $q_\varepsilon$ is found among the points $\bar\gamma(t)$ with $\mathcal I(\bar\gamma(t))\ge c-\varepsilon$. Indeed, if $\|\mathcal I'(\bar\gamma(t))\|_{E^*}>\sqrt\varepsilon$ for all these points, the deformation argument of \cite{ArcoyaBoccardo,MawhinWillem} (recall that $\Psi\equiv0$) provides, for every sufficiently small $\tau>0$, a continuous path $\gamma^*$ with the same end-points such that:
\begin{enumerate}[label=(\roman*)]
\item $\gamma^*(t)=\bar\gamma(t)$ for every $t$ with $\mathcal I(\bar\gamma(t))<c-\varepsilon$; in particular, $\gamma^*(0)=e_0$ and $\gamma^*(1)=e_1$, since $\varepsilon<c-c_1$;
\item $\|\gamma^*(t)-\bar\gamma(t)\|\le\tau$ for every $t\in[0,1]$;
\item $\Upsilon(\gamma^*)\le\Upsilon(\bar\gamma)-\tau\sqrt\varepsilon\le\Upsilon(\bar\gamma)-\sqrt\varepsilon\,d(\gamma^*,\bar\gamma)$.
\end{enumerate}
Property (iii) contradicts \eqref{eq:AS-ekeland}, provided that $\gamma^*\in\mathcal N_r$. In \cite{ArcoyaSportelli}, the blow-up of $\mathcal I$ at $\partial\Lambda$ is used to choose $r$ so that $\bar\gamma$ lies in the interior of $\mathcal N_r$, which gives $\gamma^*\in\mathcal N_r$ for $\tau$ small.

Under \eqref{eq:AS-boundary}, we argue instead as follows. If $\mathcal I(\bar\gamma(t))\ge c-\varepsilon$, then
\[
\ell\le c-\varepsilon\le\mathcal I(\bar\gamma(t))\le\Upsilon(\bar\gamma)\le c+\tfrac\varepsilon2\le c+1
\qquad\text{and}\qquad
\|\bar\gamma(t)\|\le\|\gamma(t)\|+\sqrt\varepsilon\le R,
\]
so that
$\operatorname{dist}(\bar\gamma(t),E\setminus\Lambda)\ge\rho_R$
by \eqref{eq:AS-boundary}. Since $R$ does not
depend on $r$, we may choose $r\le\rho_R/2$
and $\tau\le r$. Then, by (ii),
$\operatorname{dist}(\gamma^*(t),E\setminus\Lambda)
\ge\rho_R-\tau\ge r$ at these points, while,
by (i), $\gamma^*(t)=\bar\gamma(t)$ at the
remaining ones. Hence
$\gamma^*\in\mathcal N_r$, and the
contradiction with \eqref{eq:AS-ekeland} shows
that there exists $t$ with
$\mathcal I(\bar\gamma(t))\ge c-\varepsilon$
and $\|\mathcal I'(\bar\gamma(t))\|_{E^*}\le\sqrt\varepsilon$.
The point $q_\varepsilon:=\bar\gamma(t)$
satisfies the conclusion, since
$\mathcal I(q_\varepsilon)\le
\Upsilon(\bar\gamma)
\le c+\frac\varepsilon2$.
\end{proof}

We are now in a position to prove Theorem~\ref{thm:H2}.

\begin{proof}[Proof of Theorem~\ref{thm:H2}]
Let $v\in V_2(\mu)$, so that \eqref{hyp:H2} holds, and let $u_1$ be the local minimum given by Corollary~\ref{Th_minimo}, which satisfies
\[
J_v(u_1)=m_v=\min_{a\in[d_v,0]}h_v(a)<0\qquad\text{and}\qquad d_v<\inf_{\mathbb{R}}u_1=a^{\#}<0 .
\]

\emph{Step 1: a Palais--Smale sequence at the level $c(v)$.} By
Proposition~\ref{prop:path}, $\Gamma\neq\emptyset$, and by
\eqref{eq:mountain_pass_level}, $J_v$ has the mountain pass geometry with
respect to $\Gamma$; in particular, $c(v)$ is finite and $c(v)>m_v$. Let
$\varepsilon\in(0,\min\{1,c(v)-m_v\})$ and $\gamma\in\Gamma$ with
$\max_{[0,1]}J_v\circ\gamma\le c(v)+\frac\varepsilon2$. Since Theorem~\ref{thm:AS}
deals with paths with fixed end-points, we fix $e:=\gamma(1)$ and consider
$\Gamma_e:=\{\eta\in C([0,1];X):\ \eta(0)=u_1,\ \eta(1)=e\}$. As $e$ satisfies the
end-point conditions in \eqref{mountain pass points}, we have
$\gamma\in\Gamma_e\subset\Gamma$, so that the minimax level $c_e$ over $\Gamma_e$
satisfies $c(v)\le c_e\le c(v)+\frac\varepsilon2$, while
$\max\{J_v(u_1),J_v(e)\}=m_v<c_e$. By Lemma~\ref{lem: energia finita}(b),
\eqref{eq:AS-boundary} holds with $\ell=c(v)-1$. Hence
Theorem~\ref{thm:AS}, applied with $E=H^1(\R)$, $\Lambda=X$, $\mathcal I=J_v$,
$e_0=u_1$ and $e_1=e$ (so that $\mathcal P_\Lambda=\Gamma_e$), level $c_e$ and the
path $\gamma$, gives
$q_\varepsilon\in X$ with $|J_v(q_\varepsilon)-c(v)|\le\varepsilon$ and
$\|J_v'(q_\varepsilon)\|_{H^{-1}(\R)}\le\sqrt\varepsilon$. Taking $\varepsilon=\frac1n$ for $n$ large, we obtain a sequence $(u_n)\subset X$, $u_n:=q_{1/n}$, with
$J_v(u_n)\to c(v)$ and $\|J_v'(u_n)\|_{H^{-1}(\mathbb{R})}\to0$.

\emph{Step 2: compactness.} By Theorem~\ref{thm:strong}, up to a subsequence, $u_n\to u_2$
strongly in $H^1(\mathbb{R})$ for some critical point $u_2\in X$ of $J_v$ with $J_v(u_2)=c(v)$. Hence $u_2$ is a solution to \eqref{eq:mainequation} of mountain pass type.

\emph{Step 3: estimates of the action.} By \eqref{eq:mountain_pass_level},
$J_v(u_2)=c(v)>m_v=J_v(u_1)$; in particular, $u_1$ and $u_2$ are two distinct solutions to \eqref{eq:mainequation}. Moreover, Proposition~\ref{prop:path} gives
\[
J_v(u_2)=c(v){}<m_v+S_v={}J_v(u_1)+S_v .
\]
Finally, assume that $\|\mu\|<\varphi_1(v)$. By Proposition~\ref{prop:propiedades hv}(b) and the definition of $\varphi_1$ in \eqref{eq:Lambda0},
\[
h_v(d_v)=S_v-\frac{2-v^2}{2}\,\|\mu\|>S_v-\frac{2-v^2}{2}\,\varphi_1(v)=0,
\]
and \eqref{eq:mountain_pass_level} yields $J_v(u_2)=c(v)\ge h_v(d_v)>0$.
\end{proof}

\section{Sufficient conditions and examples}
\label{sec:examples}

By \eqref{eq:Lambda0}, both hypotheses \eqref{hyp:H1} and \eqref{hyp:H2}  are satisfied whenever $\|\mu\|\le\varphi_1(v)$ (see Section~\ref{subsec:sufficient}). In this section we complement that sufficient condition with a
necessary one, and we compare \eqref{hyp:H2} with the hypothesis under which a first
solution is obtained in \cite{Maris}, namely hypothesis \eqref{hyp:H1}.
We shall see
that neither of the two conditions implies the other, so that \eqref{hyp:H2} is
qualitatively different from \eqref{hyp:H1}. In terms of the sets $V_1(\mu)$ and $V_2(\mu)$ of admissible
velocities defined in the Introduction, we shall see that, for every
$v\in(0,\sqrt2)$, there are measures $\mu$ with
$v\in V_2(\mu)\setminus V_1(\mu)$ and measures $\mu$ with
$v\in V_1(\mu)\setminus V_2(\mu)$, whereas $v\in V_1(\mu)\cap V_2(\mu)$
whenever $\|\mu\|\le\varphi_1(v)$, by Corollary~\ref{cor:interval}.

Denote
\begin{align}
\Lambda_1(v)&:=\sup_{a\in[{d_v},\,0)}\Phi_1(a),
&&\Phi_1(a):=\frac{4F_{v}(a)}{-a(2+a)},\label{eq:Lambda1}
\\
\Lambda_2(v)&:=\sup_{a\in ({d_v},0]}\Phi_2(a),
&&\Phi_2(a):=\frac{4F_{v}({d_v})-4F_{v}(a)}{(1+a)^2-\tfrac{v^2}{2}}.\label{eq:Lambda2}
\end{align}

\begin{remark}\label{rem:maximaLambdas}
Note that $\Phi_1$ and $\Phi_2$ are nonnegative and
\[
\lim_{a\nearrow 0}\Phi_1(a)=\lim_{a\searrow {d_v}}\Phi_2(a)=0 .
\]
Therefore, the suprema in \eqref{eq:Lambda1} and \eqref{eq:Lambda2} are actually maxima.
\end{remark}

The following lemma compares the thresholds $\varphi_1$,
$\Lambda_1$ and $\Lambda_2$, and relates them to the two hypotheses. In terms
of the sets of admissible velocities, assertions \eqref{item:implicationH1}
and \eqref{item:conseqH2} read
\[
\big\{v\in(0,\sqrt2):\ \|\mu\|\le\Lambda_1(v)\big\}\subset V_1(\mu),
\qquad
V_2(\mu)\subset\big\{v\in(0,\sqrt2):\ \|\mu\|<\Lambda_2(v)\big\},
\]
and, by assertion \eqref{item:Lambdas}, the first inclusion improves the one
given for $V_1(\mu)$ by Corollary~\ref{cor:interval}.

\begin{lemma}\label{lem:Lambdas}
\begin{enumerate}[label=(\alph*),ref=\alph*]
\item \label{item:Lambdas} $\varphi_1(v)<\Lambda_1(v)<\Lambda_2(v)$.
\item \label{item:implicationH1} If $\|\mu\|\leq\Lambda_1(v)$, then
\eqref{hyp:H1} holds.
\item \label{item:conseqH2} If \eqref{hyp:H2} holds, then $\|\mu\|<\Lambda_2(v)$.
\end{enumerate}
\end{lemma}

\begin{proof}
Direct computations yield
\[\Phi_1({d_v})=\varphi_1(v),\qquad
\Phi_1'({d_v})=\frac{4\sqrt2\,v\,F_{v}({d_v})}{\left(1-\frac{v^2}{2}\right)^2}>0.\]
Hence, taking ${d_v}<a<0$ with $a$ close to ${d_v}$ leads to
$\Lambda_1(v)\geq\Phi_1(a)>\Phi_1({d_v})=\varphi_1(v)$.
On the other hand, to prove $\Lambda_1(v)<\Lambda_2(v)$, we write $\Phi_1$ and $\Phi_2$ as mean values. Set $c_*:=\frac{v^2}{2}$ and
\[
K(r):=\frac{(1-r)\sqrt{2r-v^2}}{r},\qquad r\in[c_*,1].
\]
Since $4\sqrt{W_v(s)}=2(1+s)\,K\big((1+s)^2\big)$ for $s\in[d_v,0]$, the change of variables $r=(1+s)^2$ gives $4F_v(a)=\int_{(1+a)^2}^1K(r)\,dr$ for every $a\in[d_v,0]$. Bearing in mind that $-a(2+a)=1-(1+a)^2$ and $(1+a)^2-\frac{v^2}{2}=(1+a)^2-c_*$, definitions \eqref{eq:Lambda1}--\eqref{eq:Lambda2} read, with $x=(1+a)^2$,
\begin{equation}\label{eq:averages}
\Phi_1(a)=\frac{1}{1-x}\int_x^1K(r)\,dr,\qquad \Phi_2(a)=\frac{1}{x-c_*}\int_{c_*}^xK(r)\,dr,
\end{equation}
that is, $\Phi_1(a)$ and $\Phi_2(a)$ are the mean values of $K$ on $[x,1]$ and on $[c_*,x]$, respectively. We claim that
\begin{equation}\label{eq:K-asym}
K(c_*+y)>K(1-y),\qquad y\in\big(0,\tfrac{1-c_*}{2}\big).
\end{equation}
Indeed, since $2(c_*+y)-v^2=2y$ and $2(1-y)-v^2=2(1-c_*-y)$, inequality \eqref{eq:K-asym} is equivalent to
\[
(1-c_*-y)(1-y)^2>y\,(c_*+y)^2,
\]
which holds because $1-c_*-y>y$ and $1-y>c_*+y$ for $y\in\big(0,\frac{1-c_*}{2}\big)$.

By Remark~\ref{rem:maximaLambdas} and since $\Phi_1'(d_v)>0$, there exists $a^*\in(d_v,0)$ such that $\Lambda_1(v)=\Phi_1(a^*)$. Let $x^*:=(1+a^*)^2\in(c_*,1)$, $\tilde x:=1+c_*-x^*\in(c_*,1)$, and let $\tilde a\in(d_v,0)$ be such that $(1+\tilde a)^2=\tilde x$. Since $\tilde x-c_*=1-x^*$, the change of variables $r\mapsto1+c_*-r$ in \eqref{eq:averages} gives
\[
\Lambda_1(v)=\Phi_1(a^*)=\frac{1}{\tilde x-c_*}\int_{c_*}^{\tilde x}K(1+c_*-r)\,dr .
\]
Therefore, by \eqref{eq:averages},
\begin{align*}
(\tilde x-c_*)\big(\Phi_2(\tilde a)-\Lambda_1(v)\big)&=\int_{c_*}^{\tilde x}K(r)\,dr-\int_{1+c_*-\tilde x}^{1}K(r)\,dr\\
&=\int_0^{\delta}\big(K(c_*+y)-K(1-y)\big)\,dy,
\end{align*}
where $\delta:=\min\{\tilde x-c_*,\,1-\tilde x\}\in\big(0,\frac{1-c_*}{2}\big]$. Indeed, if $\tilde x\le\frac{1+c_*}{2}$, the two intervals of integration are disjoint and $\delta=\tilde x-c_*$, while if $\tilde x>\frac{1+c_*}{2}$, the integrals over their intersection $[1+c_*-\tilde x,\tilde x]$ cancel out and $\delta=1-\tilde x$. By \eqref{eq:K-asym}, the last integral is positive, and thus $\Lambda_2(v)\ge\Phi_2(\tilde a)>\Lambda_1(v)$. This completes the proof of assertion~\eqref{item:Lambdas}.

For assertion \eqref{item:implicationH1}, property (a) of
Proposition~\ref{prop:propiedades hv} recasts as
\begin{equation}\label{eq:hphi}
h_v(a)\geq -a(2+a)\big(\Phi_1(a)-\|\mu\|\big),\qquad a\in[{d_v},0).
\end{equation}
By Remark~\ref{rem:maximaLambdas}, there is $a^*\in[{d_v},0)$ with
$\Lambda_1(v)=\Phi_1(a^*)$. Hence, if $\|\mu\|\le\Lambda_1(v)$, then
$h_v(a^*)\ge -a^*(2+a^*)(\Lambda_1(v)-\|\mu\|)\ge0$, which is \eqref{hyp:H1}.

Finally, from properties (a) and (b) of Proposition~\ref{prop:propiedades hv} we derive
\begin{equation}\label{eq:hpsi}
h_v(a)-h_v({d_v})\geq \Big[(1+a)^2-\tfrac{v^2}{2}\Big]\big(\|\mu\|-\Phi_2(a)\big),
\qquad a\in({d_v},0].
\end{equation}
Thus, if $\|\mu\|\geq\Lambda_2(v)$, then $h_v(a)\geq h_v({d_v})$ for every
$a\in[{d_v},0]$, so that \eqref{hyp:H2} does not hold. This proves assertion
\eqref{item:conseqH2}.
\end{proof}

For the Dirac delta both inclusions are equalities, as the
following example shows.

\begin{example}[the Dirac delta]\label{ex:delta}
For $\mu=M\delta_0$, with $M>0$, the function $h_v$ is explicit:
\begin{equation}\label{eq:explicit_h_delta}
\begin{aligned}
h_v^\delta(a):=&h_v(a)=J_v(u_a)=4F_{v}(a)+M a(a+2),
\\[2pt]
(h_v^\delta)'(a)=&2(1+a)\left[M-\frac{2\sqrt{W_{v}(a)}}{1+a}\right].
\end{aligned}
\end{equation}
For $M<\varphi_\delta(v)$, where
\begin{equation}\label{eq:varphi_delta}
\varphi_\delta(v):=\max_{a\in[d_v,0]}\frac{2\sqrt{W_v(a)}}{1+a},
\end{equation}the function $h_v^\delta$ has a local maximum
at $a_2$ and a local minimum at $a_1>a_2$, and $u_{a_2},u_{a_1}$ are the two solutions. More precisely, by \cite[Proposition~3.1]{Maris}, equation \eqref{eq:mainequation} with $\mu=M\delta_0$ has exactly two solutions if $M<\varphi_\delta(v)$, only one if $M=\varphi_\delta(v)$, and none if $M>\varphi_\delta(v)$. Moreover, it is shown in \cite[Section~3]{Maris} that there exists $a_\star\in(d_v,0)$ such that the function $a\mapsto\frac{2\sqrt{W_v(a)}}{1+a}$ is strictly increasing on $[d_v,a_\star]$ and strictly decreasing on $[a_\star,0]$.

Since $h_v^\delta(a)=-a(2+a)\big(\Phi_1(a)-M\big)$ and
$h_v^\delta(a)-h_v^\delta({d_v})=\big[(1+a)^2-\tfrac{v^2}{2}\big]\big(M-\Phi_2(a)\big)$, one checks directly
that \eqref{hyp:H1} is equivalent to $M\leq\Lambda_1(v)$ and that
\eqref{hyp:H2} is equivalent to $M<\Lambda_2(v)$. Hence, for the Dirac delta both
implications of Lemma~\ref{lem:Lambdas} are equivalences, so that the thresholds
$\Lambda_1(v)$ and $\Lambda_2(v)$ are sharp. In particular, if
$\Lambda_1(v)<M<\Lambda_2(v)$, then \eqref{hyp:H2} holds while \eqref{hyp:H1}
does not. In other words,
\[
V_1(M\delta_0)=\big\{v\in(0,\sqrt2):\ M\le\Lambda_1(v)\big\},
\quad
V_2(M\delta_0)=\big\{v\in(0,\sqrt2):\ M<\Lambda_2(v)\big\},
\]
so that $V_1(M\delta_0)\subset V_2(M\delta_0)$ by
Lemma~\ref{lem:Lambdas}\eqref{item:Lambdas}, and
$v\in V_2(M\delta_0)\setminus V_1(M\delta_0)$ whenever
$\Lambda_1(v)<M<\Lambda_2(v)$. In particular, for every $v\in(0,\sqrt2)$ there
are measures $\mu$ with $v\in V_2(\mu)\setminus V_1(\mu)$.

Let us also show that $\Lambda_1(v)<\varphi_\delta(v)$, so that, even for the Dirac delta, hypothesis \eqref{hyp:H1} does not capture the whole range of masses for which solutions exist. Take $M=\varphi_\delta(v)$ in \eqref{eq:explicit_h_delta}. By the monotonicity properties recalled above, $(h_v^\delta)'\ge0$ on $[d_v,0]$, with equality only at $a_\star$, so that $h_v^\delta$ is strictly increasing on $[d_v,0]$. Bearing in mind that $h_v^\delta(0)=0$, we deduce that $h_v^\delta(a)<0$ for every $a\in[d_v,0)$. Since $h_v^\delta(a)=-a(2+a)\big(\Phi_1(a)-\varphi_\delta(v)\big)$ and $-a(2+a)>0$ for $a\in[d_v,0)$, it follows that $\Phi_1(a)<\varphi_\delta(v)$ for every $a\in[d_v,0)$, and Remark~\ref{rem:maximaLambdas} yields $\Lambda_1(v)<\varphi_\delta(v)$.

Moreover, for $\mu=M\delta_0$ the necessary condition \eqref{eq:necessary} reads $M\le\kappa(v):=\frac{2(2-v^2)^{3/2}}{v(\sqrt2+v)}$, and $\varphi_\delta(v)<\kappa(v)$. Indeed, since $|a|(a+2)=1-(1+a)^2$, $1+a\ge\frac{v}{\sqrt2}$ and $t\mapsto\frac{1-t^2}{t}$ is decreasing, Lemma~\ref{lem:Wprops}(e) gives, for every $a\in[d_v,0]$,
\[
\frac{2\sqrt{W_v(a)}}{1+a}\ \le\ \sqrt{2-v^2}\,\frac{1-(1+a)^2}{1+a}\ \le\ \frac{(2-v^2)^{3/2}}{\sqrt2\,v}\ <\ \kappa(v),
\]
where the last inequality is equivalent to $v<\sqrt2$. As a consequence, both inequalities in $v_1(\mu)\le v_c(\mu)\le\bar v$ are strict for $\mu=M\delta_0$, provided that $V_1(M\delta_0)\neq\emptyset$, that is, $M\le\Lambda_1(v)$ for some $v\in(0,\sqrt2)$. Indeed, $\kappa$ is strictly decreasing, so that $\bar v=\kappa^{-1}(M)$, and $\varphi_\delta$ is strictly decreasing \cite[Section~3]{Maris}, so that $v_c(\mu)=\varphi_\delta^{-1}(M)$ by \cite[Proposition~3.1]{Maris}. Hence $\kappa(v_c(\mu))>\varphi_\delta(v_c(\mu))=M$, that is, $v_c(\mu)<\bar v$. On the other hand, $\Lambda_1$ is continuous, since $\Phi_1$ depends continuously on $(v,a)$ and, by Lemma~\ref{lem:Wprops}(e), $\Phi_1(a)\le\frac{2\sqrt{2-v^2}\,|a|}{2+a}$ tends to $0$ as $a\to0$, uniformly in $v$. Since $\Lambda_1(v_c(\mu))<\varphi_\delta(v_c(\mu))=M$, we deduce that $\Lambda_1<M$ in a neighborhood of $v_c(\mu)$, and, $V_1(\mu)$ being an interval with left endpoint $0$, $v_1(\mu)<v_c(\mu)$.

\end{example}

The converse of assertion \eqref{item:implicationH1} of Lemma~\ref{lem:Lambdas} fails for
general measures: by Proposition~\ref{prop:spread} below, \eqref{hyp:H1} may hold
for measures of mass larger than $\Lambda_2(v)>\Lambda_1(v)$.

In what follows, $h_v^\delta$ always denotes the function \eqref{eq:explicit_h_delta} associated
with $\mu=M\delta_0$, and $h_v$ the one associated with a general measure
$\mu$.

The next lemma compares the two functions when $\mu$ is supported
in a small interval. It will allow us to transfer the conclusions of
the previous example to measures other than the Dirac delta.

\begin{lemma}\label{lem:sandwich}
Assume that $\|\mu\|=M$ and $\supp\mu\subset[-\ell,\ell]$ for some $\ell>0$. Then
\begin{align}
&h_v({d_v})=h_v^\delta({d_v}), \label{eq:same_extrema_h}
\\
&h_v^\delta(a)\le h_v(a)\le h_v^\delta(a)+\frac{(2-v^{2})^{3/2}}{2}M\ell,\qquad a\in[{d_v},0],\label{eq:sandwich_h}
\\
&h_v(a)\le2\sqrt{2-v^{2}}\, a^2-M|a|e^{-\sqrt{2-v^{2}}\ell}<0,
\qquad a\in[{d_v},0),\ |a|<\eta_\ell,\label{eq:uppper_bound_h}
\end{align}
where $\eta_\ell:=\dfrac{M e^{-\sqrt{2-v^{2}}\ell}}{2\sqrt{2-v^{2}}}$.
\end{lemma}

\begin{proof}
Since $\|\mu\|=M$, \eqref{eq:same_extrema_h} follows by Proposition~\ref{prop:propiedades hv}(b). Also, the
first inequality in \eqref{eq:sandwich_h} is simply property (a) in
Proposition~\ref{prop:propiedades hv}. For the second inequality,
the properties of $u_a$ collected in Section~\ref{sec:preliminaries} and
\eqref{eq:explicit_h_delta} lead to
\begin{align}
\nonumber h_v(a)&\leq J_v(u_a)=4F_{v}(a)+\int_\R u_a(2+u_a)\,d\mu
\\
&=h_v^\delta(a)-Ma(a+2)+\int_\R u_a(2+u_a)\,d\mu.
\label{eq:bound_h_M}
\end{align}
Let us estimate the last integral. Recall that the function $x\mapsto u_a(x)(2+u_a(x))$ is
negative, even and increasing in $(0,\infty)$. Bearing in mind also that
$\mu([-\ell,\ell])=M$, we derive
\begin{equation}\label{eq:int_u_a_bound}
\int_\R u_a(2+u_a)\,d\mu\leq \int_{-\ell}^\ell u_a(2+u_a)\,d\mu\leq u_a(\ell)(2+u_a(\ell))M.
\end{equation}
Since $u_a'=\sqrt{W_{v}(u_a)}$ on $[0,\infty)$ by \eqref{eq:defua} and
Lemma~\ref{lem:Wprops}(e), it follows
\begin{align}
\nonumber u_a(\ell)(2+u_a(\ell))&=2u_a(\ell)+u_a(\ell)^2\leq 2u_a(\ell)+a^2
\\ \nonumber
&=a(2+a)+2\int_0^\ell\sqrt{W_{v}(u_a(s))}\,ds
\\ \nonumber
&\leq a(2+a)+2\int_0^\ell \frac{\sqrt{2-v^{2}}}{2}\,|u_a(s)|(u_a(s)+2) \,ds
\\
&\leq a(2+a)+\ell\frac{(2-v^{2})^{3/2}}{2}.
\label{eq:u_a_bound}
\end{align}
Plugging \eqref{eq:u_a_bound} into
\eqref{eq:int_u_a_bound} yields
\[\int_\R u_a(2+u_a)\,d\mu\leq \left(a(2+a)+\ell\frac{(2-v^{2})^{3/2}}{2}\right)M,\]
and combining this with \eqref{eq:bound_h_M} completes the proof of \eqref{eq:sandwich_h}.

For proving \eqref{eq:uppper_bound_h}, we argue as above to obtain
$h_v(a)\leq 4F_{v}(a)+\int_\R u_a(2+u_a)\,d\mu$, and we estimate $4F_{v}(a)\le2\sqrt{2-v^{2}}\, a^2$ by
Lemma~\ref{lem:Wprops}(e).
Moreover, the decay estimate \eqref{eq:uadecay} gives
$-u_a(\ell)\ge|a|e^{-\sqrt{2-v^{2}}\ell}$, and $s(s+2)\le s$ on $[-1,0]$, so that
$u_a(\ell)(u_a(\ell)+2)\le -|a|e^{-\sqrt{2-v^{2}}\ell}$. As a consequence,
$\int_\R u_a(u_a+2)\,d\mu\le -M|a|e^{-\sqrt{2-v^{2}}\ell}$, which concludes the proof of
\eqref{eq:uppper_bound_h}.
\end{proof}

The next result shows that \eqref{hyp:H2} holds for sufficiently concentrated
compactly supported measures whose mass is bounded from above by $\Lambda_2(v)$. In
addition, \eqref{hyp:H1} fails for concentrated measures whose mass is bounded from
below by $\Lambda_1(v)$. In particular, if $\Lambda_1(v)<M<\Lambda_2(v)$, then
$v\in V_2(\mu)\setminus V_1(\mu)$ for every sufficiently concentrated measure
$\mu$ of mass $M$, so that the situation described in the example above
is not exclusive of the Dirac delta.

\begin{proposition}\label{prop:H2_not_H1}
Let $M>0$, $\eta_0:=\frac{Me^{-\sqrt{2-v^{2}}}}{2\sqrt{2-v^{2}}}$, and
\begin{align*}
D_2&:=h_v^\delta({d_v})-\min_{[{d_v},\,0]}h_v^\delta, &\ell_2&:=\frac{2D_2}{(2-v^{2})^{3/2}M},
\\
D_1&:=-\max_{[{d_v},\,-\eta_0]}h_v^\delta, &\ell_1&:=\min\Big\{1,\ \frac{2D_1}{(2-v^{2})^{3/2}M}\Big\}.
\end{align*}
(If $\eta_0>|d_v|$, the interval $[d_v,-\eta_0]$ is empty; in that case we set $D_1:=+\infty$ and $\ell_1:=1$.)
Let $\mu$ be a positive Borel measure with $\|\mu\|=M$ and $\supp\mu\subset[-\ell,\ell]$ for
some $\ell>0$. The following statements hold:
\begin{enumerate}[label=(\alph*)]
\item If $M<\Lambda_2(v)$, then $D_2>0$ and, for $\ell<\ell_2$, \eqref{hyp:H2} is
satisfied.
\item If $M>\Lambda_1(v)$, then $D_1>0$ and, for $\ell<\ell_1$, \eqref{hyp:H1} is not
satisfied.
\end{enumerate}
\end{proposition}

\begin{proof}
Assume first that $M<\Lambda_2(v)$. By Example~\ref{ex:delta}, \eqref{hyp:H2} holds
for the Dirac delta of mass $M$, and hence $D_2>0$. By \eqref{eq:sandwich_h} and
\eqref{eq:same_extrema_h} in Lemma~\ref{lem:sandwich} and by the choice of $\ell$, we derive
\[
\begin{aligned}
\min_{[{d_v},\,0]}h_v\ &\le\ \min_{[{d_v},\,0]} h_v^\delta+\frac{(2-v^{2})^{3/2}}{2}M\ell
\ <\ \min_{[{d_v},\,0]} h_v^\delta+D_2
\\[2pt]
&=\ h_v^\delta({d_v})\ =\ h_v({d_v}),
\end{aligned}
\]
which is precisely \eqref{hyp:H2}.

Assume now that $M>\Lambda_1(v)$ and $\ell<\ell_1$. In this case, \eqref{hyp:H1} does
not hold for the Dirac delta of mass $M$ by Example~\ref{ex:delta}, which implies that
$D_1>0$. By \eqref{eq:uppper_bound_h} in Lemma~\ref{lem:sandwich}, $h_v<0$ on
$[d_v,0)\cap(-\eta_0,0)$, since $\ell\le1$ gives $\eta_\ell\ge\eta_0$. Moreover,
\[h_v(a)\le h_v^\delta(a)+\frac{(2-v^{2})^{3/2}}{2}M\ell<h_v^\delta(a)+D_1\le0,\qquad a\in[{d_v},-\eta_0].\]
Therefore, \eqref{hyp:H1} is not satisfied.
\end{proof}

In contrast to Proposition~\ref{prop:H2_not_H1}, the following result establishes that
\eqref{hyp:H1} holds but \eqref{hyp:H2} fails for spread-out measures, that is,
measures having large mass but small height. In other words, $v\in V_1(\mu)\setminus V_2(\mu)$ for these
measures.

\begin{proposition}\label{prop:spread}
Let $\mu=\rho\,dx$ with $\rho\ge0$, $\rho\in L^1(\R)\cap L^\infty(\R)$, and
$M:=\int_\R\rho$. Assume that
\[\|\rho\|_\infty<\frac{\Lambda_3(v)}{\Lambda_2(v)},
\qquad\text{where}\qquad
\Lambda_3(v):=\sup_{a\in({d_v},0)}\frac{F_{v}(a)\,W_{v}(a)}{a^2}.\]
Then, for $\Lambda_2(v)\leq M<\|\rho\|_\infty^{-1}\Lambda_3(v)$, \eqref{hyp:H2} fails
and \eqref{hyp:H1} holds.
\end{proposition}

\begin{proof}
The fact that \eqref{hyp:H2} fails is a direct consequence of assertion
\eqref{item:conseqH2} in Lemma~\ref{lem:Lambdas}. Let us show that \eqref{hyp:H1}
holds. To do so, fix $a\in({d_v},0)$ with
\[F_{v}(a)C_a>M\|\rho\|_\infty,\qquad\text{where } C_a:=W_{v}(a)/a^2,\]
and let $u\in H^1(\R)$ with $\inf u=a$ and $u\leq 0$ on $\R$. Note that
$|u(u+2)|\leq 2|u|$ on $[-1,0]$. Hence, H\"older's inequality yields
\[
\frac12\Big|\int_\R u(u+2)\, d\mu\Big|\leq \int_\R|u|\rho\, dx
\le \|u\|_{L^2}\|\rho\|_{L^2}\leq \|u\|_{L^2}\sqrt{M\|\rho\|_\infty}.
\]
Moreover, since $s\mapsto W_{v}(s)/s^2=\frac14(s+2)^2\big(2-\frac{v^2}{(1+s)^2}\big)$ is
increasing on $({d_v},0]$, it follows that $W_{v}(s)\ge C_as^2$ on $[a,0]$, and thus
\[
\Big|\int_\R u(u+2)\, d\mu\Big| \le 2\sqrt{\frac{M\|\rho\|_\infty}{C_a}\int_\R W_{v}(u)\,dx}
\leq 2\sqrt{\frac{M\|\rho\|_\infty}{C_a}J_v^\infty(u)}.
\]
Summarizing,
\[J_v(u)\geq g\big(J_v^\infty(u)\big),\qquad \text{where }
g(t)=t-\sqrt{\frac{4M\|\rho\|_\infty}{C_a}\,t}.\]
By Lemma~\ref{lem:maris22} applied on each side of a point where $u$
attains its infimum, $J_v^\infty(u)\ge 4F_{v}(a)$, so the choice of $a$ gives
$J_v^\infty(u)>M\|\rho\|_\infty/C_a$. Hence, $g$ being increasing for
$t\ge M\|\rho\|_\infty/C_a$ yields $J_v(u)\ge g(4F_{v}(a))$. Taking now the infimum over $u$
leads to
\[
h_v(a)\ge 4\sqrt{F_{v}(a)}\Big(\sqrt{F_{v}(a)}-\sqrt{\frac{M\|\rho\|_\infty}{C_a}}\Big)\ >\  0 .\qedhere
\]
\end{proof}

Measures satisfying the hypotheses of
Proposition~\ref{prop:spread} exist for every $v\in(0,\sqrt2)$: for instance,
$\mu=\varepsilon\chi_{[-L,L]}\,dx$ with
$0<\varepsilon<\Lambda_3(v)/\Lambda_2(v)$ and
$\Lambda_2(v)\le2L\varepsilon<\Lambda_3(v)/\varepsilon$. Summing up,
Corollary~\ref{cor:interval}, Example~\ref{ex:delta} and
Proposition~\ref{prop:spread} show that, for every $v\in(0,\sqrt2)$, each of
the sets $V_1(\mu)\cap V_2(\mu)$, $V_2(\mu)\setminus V_1(\mu)$ and
$V_1(\mu)\setminus V_2(\mu)$ contains $v$ for a suitable measure $\mu$. In
particular, neither of the hypotheses \eqref{hyp:H1} and \eqref{hyp:H2}
implies the other.

\section*{Acknowledgments}

The results of this paper were presented by D.A. at ``Structural and Geometric Features of PDE \& Systems'', INdAM Workshop, B\k{e}dlewo, Poland, 23--27 November 2026. He thanks the organizers for the invitation.

D.A. and M. M-T.  were supported by MICIU/AEI/10.13039/501100011033 and by ERDF/EU under Grant PID2025-173281NB-I00  and by the Junta de Andaluc\'{\i}a (Research Group FQM-116).

S. L-M. and M. M-T. were supported by the Spanish MCIU/AEI project PID2024-156079NA-I00.

M. M-T. acknowledges also the support of the FPU predoctoral fellowship of the Spanish Ministry of Universities (FPU21/05578).

\medskip
\noindent\textbf{Use of AI tools.} This work was started before the summer of 2025 without any use of artificial intelligence, and by September a first draft containing the main ideas on which the rest of the paper is based had been completed. From then on, the authors used large language models, mainly Claude (Anthropic) and, to a lesser extent, Gemini (Google), to improve, extend and deepen that work. These tools were used in an exploratory way to produce proofs and arguments under close guidance from the authors, through numerous iterations, each of them thoroughly checked by the authors. They were also used to review the proofs critically, which helped to detect gaps that were subsequently fixed, and to improve the language, structure, notation and LaTeX source of the manuscript. The final text is the result of an in-depth revision and a personal final writing by the authors, who have verified every statement and proof and take full responsibility for the content of the paper.

\end{document}